\documentclass[12pt]{amsart}
\usepackage[margin=1.1in]{geometry}
\usepackage{amsmath,amssymb,amsthm,mathtools}
\usepackage{booktabs}
\usepackage{tikz}
\usetikzlibrary{arrows.meta,positioning,matrix}
\usepackage[colorlinks=true,linkcolor=blue,citecolor=blue,urlcolor=blue]{hyperref}

\theoremstyle{plain}
\newtheorem{theorem}{Theorem}[section]
\newtheorem{lemma}[theorem]{Lemma}
\newtheorem{proposition}[theorem]{Proposition}
\newtheorem{corollary}[theorem]{Corollary}
\theoremstyle{definition}

\theoremstyle{remark}
\newtheorem{remark}[theorem]{Remark}
\newtheorem{question}[theorem]{Question}

\title{Rapid generation of $\mathrm{SL}_2(\mathbb Z_n)$}

\author{Esen Aksoy}
\address{Department of Mathematics, Purdue University, West Lafayette, IN 47907, USA}
\email{eaksoyzc@gmail.com}

\author{Jeremy Chapman}
\address{Department of Mathematics, Lyon College, Batesville, AR 72501, USA}
\email{jeremy.chapman@lyon.edu}

\date{\today}

\begin{document}

\begin{abstract}
Let $A$ be a subset of the units in ${\mathbb Z}_n$, $n \ge 3$ odd. Denote by
$R(A)$ the set of matrices in $\mathrm{SL}_2({\mathbb Z}_n)$ whose first row
and first column have all their entries in $A$. There are $|A|^3$ such
matrices. How large does $A$ have to
be for $R(A)\cdot R(A)$ to contain a positive proportion of the group?

Let $\gamma(n)$ denote the smallest prime divisor of $n$. We deduce from a
convolution estimate of Babai, Nikolov and Pyber that if
$|A| \ge 3^{\frac{1}{6}}n\gamma(n)^{-\frac{1}{6}}$, then more than half the
elements of the group are in $R(A)\cdot R(A)$. If, in addition,
$n = p^\ell$, more than one eighth of the group consists of products
whose upper-left entry is a unit.

How many products have a given upper-left entry $t$? For example,
if $n = p$ is prime and $|A| \ge 6^{\frac{1}{6}}p^{\frac{5}{6}}$,
we get at least $\frac{p^2}{2}$ distinct products for each $t \ne 0$.
Here we use an estimate of Hart and Iosevich for the number of ways
of writing $t = ab+cd$. For arbitrary odd $n$ and $t$ a unit we use
Fourier analysis to estimate the variance of the multiplicity as
the off-diagonal entries vary. We also estimate the number of
solutions of $ab+cd = a'b'+c'd'$ in $A^8$.

For $n = p^\ell$ we give examples of sets $A$ of cardinality
$p^{\ell-1}$ for which $|R(A)\cdot R(A)| = |R(A)|$. More generally,
a uniform result of the form $|A| \ge Cnp^{-\theta}$ implying that
the products cover a positive proportion of the group requires
$\theta \le \frac{1}{2}$.
\end{abstract}

\maketitle

\section{Introduction}\label{sec:intro}

Let $n \ge 3$ be odd and let ${\mathbb Z}_n = {\mathbb Z}/n{\mathbb Z}$. Denote by
${\mathbb Z}_n^\times$ the group of units of ${\mathbb Z}_n$ and by
$G = \mathrm{SL}_2({\mathbb Z}_n)$ the group of two by two matrices over
${\mathbb Z}_n$ of determinant one. Given $A \subset {\mathbb Z}_n^\times$, let
\begin{equation}\label{eq:RA}
R(A) = \left\{\begin{pmatrix}a_{11}&a_{12}\\
a_{21}&a_{11}^{-1}(1+a_{12}a_{21})\end{pmatrix}:
a_{11},a_{12},a_{21} \in A\right\} \subset \mathrm{SL}_2({\mathbb Z}_n).
\end{equation}
Observe that $|R(A)| = |A|^3$ since the choice of $a_{11},a_{12}$ and
$a_{21}$ determines $a_{22}$. There are thus $|A|^6$ ordered pairs
$(S,S')$. How many different matrices $SS'$ do we get? We denote
the set of these matrices by $R(A)\cdot R(A)$. We would like to
know when its cardinality is comparable to $|G|$, and what can
be said if we prescribe the upper-left entry of $SS'$.

Here and throughout, $\gamma(n)$ denotes the smallest prime divisor of $n$,
$\tau(n)$ is the number of positive divisors of $n$ and
$\varphi(n) = |{\mathbb Z}_n^\times|$. In a sum or a product over $p \mid n$,
$p$ runs over the distinct prime divisors of $n$. Let $N$ denote the order of $G$. We have
\begin{equation}\label{eq:SL-size}
N = |\mathrm{SL}_2({\mathbb Z}_n)| = n^3\prod_{p \mid n}\left(1-\frac{1}{p^2}\right) \le n^3.
\end{equation}
Indeed, $ad-bc = 1$ is solvable in $c,d$ if and only if
$\gcd(a,b,n) = 1$, by B\'ezout's identity. For such an $(a,b)$,
$(c,d) \mapsto ad-bc$ is onto and each of its $n$ fibers has
cardinality $n$. It remains to count the pairs $(a,b)$. Modulo
each prime $p \mid n$ we lose just one pair out of $p^2$.
By the Chinese remainder theorem this leaves
$n^2\prod_{p \mid n}(1-p^{-2})$ pairs modulo $n$.

\subsection{The number of products}

Let $\mathcal U = \{T \in G:T_{11} \in {\mathbb Z}_n^\times\}$.
We have $R(A) \subset \mathcal U$. The same need not hold for the
product set. Indeed, if $1,-1 \in A$, a first row $(1,1)$ times a
first column $(1,-1)$ gives $0$. We count products both in $G$
and in $\mathcal U$.

\begin{theorem}\label{thm:mixing}
Let $A$ be a nonempty subset of ${\mathbb Z}_n^\times$. Then
\begin{equation}\label{eq:mixing-bound}
|R(A)\cdot R(A)| \ge
\frac{N}{1+\frac{2N^2}{(\gamma(n)-1)|A|^6}}.
\end{equation}
If $n$ is a prime power or if
\begin{equation}\label{eq:unit-hyp}
|A| \ge 2n\sum_{p \mid n}\frac{1}{p},
\end{equation}
then
\begin{equation}\label{eq:local-main}
|(R(A)\cdot R(A))\cap\mathcal U|
\ge \frac{N}{4\left(1+\frac{2N^2}{(\gamma(n)-1)|A|^6}\right)}.
\end{equation}
In particular, if
\begin{equation}\label{eq:mixing-hyp}
|A| \ge 3^{\frac{1}{6}}n\gamma(n)^{-\frac{1}{6}},
\end{equation}
then $R(A)\cdot R(A)$ has more than $\frac{N}{2}$ elements, and if in
addition either condition for \eqref{eq:local-main} holds, more than
$\frac{N}{8}$ of them lie in $\mathcal U$.
\end{theorem}

Observe that for $n = p^\ell$, \eqref{eq:mixing-hyp} takes the form
$|A| \ge 3^{\frac{1}{6}}p^{\ell-\frac{1}{6}}$, with the same constant for
every $\ell$. For general $n$, since
$|A| \le \varphi(n) \le n(1-\frac{1}{\gamma(n)})$, the hypothesis requires
$\gamma(n)(1-\frac{1}{\gamma(n)})^6 \ge 3$. This rules out
$\gamma(n) = 3,5,7$.

The convolution estimate of Babai, Nikolov and Pyber \cite{BNP} and a
lower bound for the dimension of a nontrivial representation of $G$ give
the first assertion. For the second, we show in Section \ref{sec:mixing}
that in either of the cases in \eqref{eq:local-main} at least half of the
$|A|^6$ ordered pairs give rise to a product in $\mathcal U$.

\subsection{Products with a prescribed entry}

How often does a given matrix $T \in G$ occur as a product? Denote the
number of solutions of $SS' = T$, $S,S' \in R(A)$, by $\nu(T)$. If the first
row of $S$ is $(a,c)$ and the first column of $S'$ is $(b,d)$, then
$T_{11} = ab+cd$. Let
\begin{equation*}
D_t = \{(a,b,c,d) \in A^4:ab+cd = t\},
\end{equation*}
where $t \in {\mathbb Z}_n$. For each element of $D_t$ we are free to choose
$S_{21}$ and $S'_{12}$ in $A$. Thus there are precisely $|A|^2|D_t|$
ordered pairs $(S,S')$ for which $(SS')_{11} = t$.

Since $\sum_t|D_t| = |A|^4$, the average of $|D_t|$ is $\frac{|A|^4}{n}$.
The sum of the squares of the deviations from this average is
$\sum_t|D_t|^2-\frac{|A|^8}{n}$. We shall need the following estimate for
the dot-product energy $\sum_t|D_t|^2$, the number of solutions of
$ab+cd = a'b'+c'd'$ with all eight variables in $A$.

\begin{proposition}\label{prop:energy}
If $A \subset {\mathbb Z}_n^\times$, then
\begin{equation}\label{eq:energy}
\mathcal E = \sum_{t \in {\mathbb Z}_n}|D_t|^2 \le \frac{|A|^8}{n}+\frac{n^2|A|^5}{\gamma(n)}.
\end{equation}
\end{proposition}

The second term on the right is at most the first if
$|A| \ge n\gamma(n)^{-\frac{1}{3}}$, in which case
$\mathcal E \le \frac{2|A|^8}{n}$. When $n$ is prime this only requires
$|A| \ge n^{\frac{2}{3}}$. The exponent $\frac{5}{6}$ in the Fourier
argument comes in when we consider the two off-diagonal entries.

Fix $t \in {\mathbb Z}_n^\times$. If $T_{11} = t$, $T_{12} = \alpha$ and
$T_{21} = \beta$, then $T_{22} = t^{-1}(1+\alpha\beta)$. Write
$\nu(t,\alpha,\beta) = \nu(T)$. The $|A|^2|D_t|$ pairs counted above are
distributed among $n^2$ matrices, so the average of $\nu(t,\alpha,\beta)$
over $\alpha,\beta$ is $\frac{|A|^2|D_t|}{n^2}$.

The zero frequency gives precisely this average. How much does a
nonzero frequency $(u,v)$ contribute? We shall estimate the
contribution of all the pairs with $\gcd(u,n) = g$ and
$\gcd(v,n) = h$ at once. This accounts for the sum
\begin{equation}\label{eq:M}
M(n) = \sum_{\substack{g \mid n,h \mid n\\ (g,h) \ne (n,n)}}\min(g,h).
\end{equation}

\begin{theorem}\label{thm:fixed-corner}
For each $t \in {\mathbb Z}_n^\times$,
\begin{equation}\label{eq:fixed-variance}
\sum_{\alpha,\beta \in {\mathbb Z}_n}
\left|\nu(t,\alpha,\beta)-\frac{|A|^2|D_t|}{n^2}\right|^2
\le M(n)n^2|A|^2|D_t|.
\end{equation}
If $D_t$ is nonempty, the number $H_t$ of distinct products with
upper-left entry $t$ satisfies
\begin{equation}\label{eq:fixed-support}
H_t \ge \frac{n^2}{1+\frac{M(n)n^4}{|A|^2|D_t|}}.
\end{equation}
\end{theorem}

In particular, to get $H_t \ge \frac{n^2}{2}$ it suffices to have
$|D_t| \ge \frac{M(n)n^4}{|A|^2}$ for this one value of $t$.
In Section \ref{sec:off-diagonal} we show
that the contribution of the frequencies corresponding to $g,h$ to the
sum of squares in Proposition \ref{prop:Sigma} is at most
$\min(g,h)|D_t|$.

To estimate the second moment of $\nu$ on $\mathcal U$ we sum
\eqref{eq:fixed-variance} over the units $t$ and add back
$\frac{|A|^4}{n^2}\sum_{t \in {\mathbb Z}_n^\times}|D_t|^2$. This last
sum is controlled by Proposition \ref{prop:energy}. We obtain an elementary proof that
at least $\frac{n^3}{12}$ products belong to $\mathcal U$ if
$|A| \ge \tau(n)^{\frac{1}{3}}n\gamma(n)^{-\frac{1}{6}}$, or, in the case
$n = p^\ell$, if $|A| \ge 6^{\frac{1}{6}}np^{-\frac{1}{6}}$. See Figure
\ref{fig:roadmap}. In Section \ref{sec:proofs} we also deduce both
estimates from Theorem \ref{thm:mixing}.

\subsection{An obstruction from reduction modulo a prime}

Suppose that $p \mid n$ is prime and that every element of $A$ is
congruent to $1$ modulo $p$. Modulo $p$ the first row and the first
column of each matrix in $R(A)$ are then $(1,1)$ and the remaining entry
is $2$. Consequently all the products reduce to the square of this one
matrix (see Figure \ref{fig:congruence}).

\begin{theorem}\label{thm:sharp}
Let $p$ be a prime dividing $n$ and let
$A = \{a \in {\mathbb Z}_n^\times:a \equiv 1\bmod p\}$. Then
$|A| = \frac{\varphi(n)}{p-1}$ and
\begin{equation*}
|R(A)\cdot R(A)| \le \frac{|\mathrm{SL}_2({\mathbb Z}_n)|}{p(p^2-1)}.
\end{equation*}
In particular, taking $p = \gamma(n)$ we obtain sets
$A \subset {\mathbb Z}_n^\times$ with $|A| \ge \frac{\varphi(n)}{\gamma(n)}$ for
which $R(A)\cdot R(A)$ occupies a proportion at most
$\frac{1}{\gamma(n)(\gamma(n)^2-1)}$ of $\mathrm{SL}_2({\mathbb Z}_n)$.
\end{theorem}

For $n = p^\ell$ we have $|A| = \frac{n}{p}$ and, in fact,
$|R(A)\cdot R(A)| = |R(A)|$. We can take more than one residue class modulo
$p$. If we take all lifts of $k$ nonzero classes, there are at most $k^6$
different products modulo $p$. Thus as long as $k = o(p^{\frac{1}{2}})$ the
proportion of the group covered by the products tends to zero as
$p$ tends to infinity. We show in Section \ref{sec:sharp} that this rules out any
uniform threshold $Cnp^{-\theta}$ with $\theta > \frac{1}{2}$. By taking
$\ell$ sufficiently large, even the single class above rules out a
threshold of the form $n^{1-\theta}$ for any fixed $\theta > 0$.

Over ${\mathbb F}_q$, $q$ a square, one can take the nonzero elements of
the subfield of order $q^{\frac{1}{2}}$. This gives an example of size
$q^{\frac{1}{2}}-1$, as in \cite[Remark 4]{CI}.

\subsection{Earlier results over fields and prime power rings}

Over a finite field ${\mathbb F}_q$ the same construction, with
$A \subset {\mathbb F}_q^*$, produces the set
\begin{equation}\label{eq:RA-field}
R(A) = \left\{\begin{pmatrix}a_{11}&a_{12}\\ a_{21}&a_{22}\end{pmatrix}
\in \mathrm{SL}_2({\mathbb F}_q):a_{11},a_{12},a_{21} \in A\right\},
\end{equation}
where $a_{22} = \frac{1+a_{12}a_{21}}{a_{11}}$. There are $|A|^6$ ordered pairs
of factors and $q^3-q$ matrices in the group, so the products can only cover
a positive proportion of the group when $|A| \gg q^{\frac{1}{2}}$.

For general generating sets $E \subset \mathrm{SL}_2({\mathbb F}_p)$, Helfgott
\cite{He} proved that if $|E| < p^{3-\delta}$, then
$|E\cdot E\cdot E| \ge c|E|^{1+\epsilon}$, where $c > 0$ and $\epsilon > 0$
depend only on $\delta$, and that if $|E| > p^\delta$, then every element of
the group is a product of a bounded number of elements of $E\cup E^{-1}$,
with a bound depending only on $\delta$. For the particular set
\eqref{eq:RA-field}, Chapman and Iosevich estimated the number of products of
two factors.

\begin{theorem}[\cite{CI}]\label{thm:CI}
There are absolute constants $C,c > 0$ such that if $A \subset {\mathbb F}_q^*$
and $|A| \ge Cq^{\frac{5}{6}}$, then $|R(A)\cdot R(A)| \ge cq^3$.
\end{theorem}

In \cite{CI} the authors wrote $\nu(T)$ as a sum of additive characters
and used Plancherel and Cauchy--Schwarz to estimate the second moment for
$T_{11} \ne 0$. Another application of Cauchy--Schwarz gives a lower bound
for the number of distinct products. The Fourier analysis is elementary
(see e.g. \cite{Io}) and no estimates for Gauss sums are needed.

Dinai pointed out to the authors of \cite{CI} that the result also follows
from the work of Babai, Nikolov and Pyber \cite{BNP}. See \cite{Di} for
Dinai's results on growth in $\mathrm{SL}_2$ over finite fields. For
estimates on the growth of $R(A)$ for smaller sets $A$ see Koh, Pham, Shen
and Vinh \cite{KPSV}. See also Garaev \cite{Ga} for explicit sum-product
estimates for small subsets of prime fields.

Chapman and Marzullo \cite{CM} considered the ring
${\mathbb Z}_q = {\mathbb Z}/q{\mathbb Z}$, $q = p^\ell$. Observe that in order to
solve for $a_{22}$ in \eqref{eq:RA-field} over this ring, it suffices to
require that $a_{11}$ be a unit. They allowed $a_{12}$ and $a_{21}$ to be
arbitrary elements of $A$ and considered the set
\begin{equation*}
P(A) = \left\{\begin{pmatrix}a_{11}&a_{12}\\a_{21}&a_{22}\end{pmatrix}
\in \mathrm{SL}_2({\mathbb Z}_q):a_{11} \in A\cap{\mathbb Z}_q^\times,
a_{12},a_{21} \in A\right\},
\end{equation*}
where ${\mathbb Z}_q^\times$ is the group of units of ${\mathbb Z}_q$.

\begin{theorem}[\cite{CM}]\label{thm:CM}
Let $q = p^\ell$, where $p$ is prime and $\ell \ge 2$, and let
$A \subset {\mathbb Z}_q\setminus\{0\}$ with $A \ne p{\mathbb Z}_q$. There are
absolute constants $C,c > 0$ such that if
$|A| \ge C\ell^{\frac{2}{3}}p^{\ell-\frac{1}{4}}$, then
$|P(A)\cdot P(A)| \ge cq^3$.
\end{theorem}

If $A$ consists of units then $P(A) = R(A)$. For fixed $\ell$ the bound
in Theorem \ref{thm:CM} requires a smaller set than
\eqref{eq:mixing-hyp} for all sufficiently large $p$. Indeed, the ratio
of the two size requirements is a constant times
$\ell^{\frac{2}{3}}p^{-\frac{1}{12}}$. The constant in Theorem
\ref{thm:mixing} is independent of $\ell$ and the result applies to
arbitrary odd moduli.

\subsection{Dot products over rings}

Covert, Iosevich and Pakianathan \cite{CIP} studied distances and dot
products over the rings ${\mathbb Z}_{p^\ell}$, Covert \cite{Co} extended the
distance result to general odd moduli, and the distance problem over finite
fields is treated in \cite{IR}. For dot products, the size required of a set
depends on which values one wants to realize.

Over ${\mathbb F}_q$, Hart and Iosevich \cite{HI} proved that the dot-product
set $\{x\cdot y:x,y \in E\}$ of a set $E \subset {\mathbb F}_q^d$ contains every
nonzero element once $|E| > q^{\frac{d+1}{2}}$. For sufficiently large odd
$n$, Nguyen and Vinh \cite[Theorem 2.3]{NV} proved that the dot-product set
of $E \subset {\mathbb Z}_n^d$ contains every element of ${\mathbb Z}_n$, nonunits
included, when $d > 2$ and
\begin{equation*}
|E| > \frac{\tau(n)n^d}{\gamma(n)^{\frac{d-2}{2}}}.
\end{equation*}
If we only ask for the units, it suffices to assume
\begin{equation*}
|E| \ge \frac{\sqrt{2}\tau(n)n^d}{\gamma(n)^{\frac{d-1}{2}}},
\end{equation*}
by a result of Vinh \cite{Vi} for sufficiently large odd $n$
(see \cite[Theorem 2.2]{NV}). This estimate applies when $d = 2$ as well.
One difficulty over ${\mathbb Z}_n$ is that multiplication by a nonzero
frequency $s$ need not permute ${\mathbb Z}_n$. Its image has
$\frac{n}{\gcd(s,n)}$ elements and can have as few as $\gamma(n)$.

For examples of deterministic multilinear estimates in Euclidean space
see Geba, Greenleaf, Iosevich, Palsson and Sawyer \cite[p.~684]{GGIPS}.
In particular, they consider bilinear averages over the surfaces
$x \cdot y = t$ for fixed $t \ne 0$.

For our purposes it is important to know how often a given dot product
occurs. In fact, to apply Theorem \ref{thm:fixed-corner} we need a lower
bound for $|D_t|$ for each $t$ under consideration. Taking $E = A \times A$,
$A \subset {\mathbb F}_q^*$, in the estimate of Hart and Iosevich \cite{HI}
(see also \cite[Theorem 5]{CI}) we obtain, for $t \ne 0$,
\begin{equation}\label{eq:field-dot-error}
\left||D_t|-\frac{|A|^4}{q}\right| \le q^{\frac{1}{2}}|A|^2,
\end{equation}
which gives the following consequence over a prime field.

\begin{corollary}\label{cor:field-corners}
Let $p$ be an odd prime and let $A \subset {\mathbb F}_p^*$ satisfy
$|A| \ge 6^{\frac{1}{6}}p^{\frac{5}{6}}$. For every
$t \in {\mathbb F}_p^*$, at least $\frac{p^2}{2}$ distinct products in
$R(A)\cdot R(A)$ have upper-left entry $t$.
\end{corollary}

\begin{proof}
Dividing the error in \eqref{eq:field-dot-error} by the main term with
$q = p$ gives at most $\frac{p^{\frac{3}{2}}}{|A|^2}$. This is at most
$\frac{1}{2}$ since $|A|^2 \ge 6^{\frac{1}{3}}p^{\frac{5}{3}} \ge
2p^{\frac{3}{2}}$ for $p \ge 3$. Hence for every $t \ne 0$,
\begin{equation*}
|A|^2|D_t| \ge \frac{|A|^6}{2p} \ge 3p^4.
\end{equation*}
For a prime modulus the only divisor pairs in \eqref{eq:M} are $(1,1)$,
$(1,p)$ and $(p,1)$, so $M(p) = 3$, and \eqref{eq:fixed-support} shows that
$H_t \ge \frac{p^2}{1+1} = \frac{p^2}{2}$.
\end{proof}

\subsection{Relation to Babai, Nikolov and Pyber}

To obtain \eqref{eq:mixing-bound} one can simply apply
\cite[Corollary 2.5]{BNP} with both sets equal to $R(A)$ and use Lemma
\ref{lem:representation}. All one needs to know about $R(A)$ is its
cardinality. For \eqref{eq:local-main} we need to know in addition how
many of the $|A|^6$ pairs give rise to a product in $\mathcal U$. For
this reason we go back in Section \ref{sec:mixing} to the convolution
estimate \cite[Theorem 2.1]{BNP} from which the product estimate follows.

What does this argument give if we prescribe a unit $t$
in the upper-left corner? Let us compare the two estimates in the case
of a prime modulus. In Theorem \ref{thm:fixed-corner} the average is taken
over the $p^2$ matrices with $T_{11} = t$. Under the hypothesis of Corollary
\ref{cor:field-corners}, \eqref{eq:field-dot-error} gives
$|D_t| \le \frac{3|A|^4}{2p}$. Since $M(p) = 3$, the right hand side of
\eqref{eq:fixed-variance} is at most $\frac{9}{2}p|A|^6$.

On the other hand, \cite{BNP} gives an upper bound of
$\frac{2N|A|^6}{\gamma(n)-1}$ for the sum of
$|\nu(T)-\frac{|A|^6}{N}|^2$ over $T \in G$, as we shall see in the proof
of Theorem \ref{thm:mixing}. For $n = p$ this is $2p(p+1)|A|^6$. We may
restrict the sum to $T_{11} = t$ and then replace $\frac{|A|^6}{N}$ by
$\frac{|A|^2|D_t|}{p^2}$, since the average minimizes the sum of squared
deviations from a constant. This gives an upper bound of $2p(p+1)|A|^6$
for the left hand side of \eqref{eq:fixed-variance}, a loss of a factor
of order $p$.

To see what this costs, recall that the sum of the multiplicities at $t$
is $|A|^2|D_t|$, comparable to $\frac{|A|^6}{p}$. Using the restricted
convolution estimate in place of \eqref{eq:fixed-variance} in the proof
of \eqref{eq:fixed-support} gives a lower bound of order
$\frac{|A|^6}{p^4}$ for $H_t$. Thus when $|A|$ is comparable to
$p^{\frac{5}{6}}$, the lower bound is only of order $p$. To obtain a
positive proportion of the $p^2$ matrices in this way we would have to
take $|A|$ comparable to $p$.

Could we recover this factor of $p$ by retaining the term
$(1-\frac{|A|^3}{N})^2$ dropped in the proof of Theorem
\ref{thm:mixing}? Write $k = p-|A|$. Since $N = p^3-p$ and $k \ge 1$,
$N-|A|^3 = k(p^2+p|A|+|A|^2)-p$ is comparable to $kp^2$.
Thus the term in question is comparable to $\frac{k^2}{p^2}$.
For $2p(p+1)|A|^6$ times this term to be at most
$\frac{9}{2}p|A|^6$, we would need $k = O(p^{\frac{1}{2}})$.

In the Fourier argument of Chapman and Iosevich \cite{CI} the
equation $ab+cd = t$ can be left alone while we sum in the two other
variables. We take advantage of this in Theorem \ref{thm:fixed-corner}.
The price we pay for working over a ring is the divisor sum $M(n)$
in \eqref{eq:M}. The number of coincidences among the dot products
is estimated separately in Proposition \ref{prop:energy}.

\section{The product count from group mixing}\label{sec:mixing}

Let $G$ be a finite group of order $N$ and let $D(G)$ denote the least
dimension of a nontrivial irreducible complex representation of $G$.
Suppose that we choose two elements of $G$ independently according to the
probability distributions $X$ and $Y$. The probability that their product
is $T$ is $(X*Y)(T) = \sum_{S \in G}X(S)Y(S^{-1}T)$. How close is this
distribution to the uniform distribution $U(T) = \frac{1}{N}$? With
$\|f\|_2^2 = \sum_{T \in G}|f(T)|^2$, Babai, Nikolov and Pyber
\cite[Theorem 2.1]{BNP} show that
\begin{equation*}
\|X*Y-U\|_2 \le \left(\frac{N}{D(G)}\right)^{\frac{1}{2}}
\|X-U\|_2\|Y-U\|_2.
\end{equation*}
In their formulation one uses the least dimension of a nontrivial
real representation. This dimension is at least $D(G)$ since, upon
complexifying, we obtain a representation of the same dimension containing
a nontrivial irreducible summand.

Let us estimate $D(G)$ for the group in Theorem \ref{thm:mixing}.

\begin{lemma}\label{lem:representation}
If $n \ge 3$ is odd, then
\begin{equation*}
D(\mathrm{SL}_2({\mathbb Z}_n)) \ge \frac{\gamma(n)-1}{2}.
\end{equation*}
\end{lemma}

\begin{proof}
Let $\rho$ be a nontrivial irreducible complex representation of
$\mathrm{SL}_2({\mathbb Z}_n)$, and for $x \in {\mathbb Z}_n$ and
$a \in {\mathbb Z}_n^\times$ put
\begin{equation*}
u(x) = \begin{pmatrix}1&x\\0&1\end{pmatrix}
\text{ and }
h(a) = \begin{pmatrix}a&0\\0&a^{-1}\end{pmatrix}.
\end{equation*}
We claim that the $u(x)$ and their transposes generate the group. The
only difficulty with row reduction is that neither entry of the first
column need be a unit. Denote these entries by $b$ and $c$. For each
prime $p \mid n$ we can choose $x$ modulo $p$ so that $b+xc$ is nonzero
modulo $p$. Indeed, if $p \mid c$, then $p$ cannot divide $b$ since the
determinant is one. Otherwise there is just one value of $x$ to avoid.
The Chinese remainder theorem gives us an $x$ for which $a = b+xc$ is a
unit in ${\mathbb Z}_n$.

Multiplying on the left by $u(x)$ and then by the transpose of
$u(-ca^{-1})$ gives a matrix with first column $(a,0)$. If the upper
right entry is $b'$, this matrix is $h(a)u(a^{-1}b')$. To obtain $h(a)$
it suffices to observe that
\begin{equation*}
u(a)\begin{pmatrix}1&0\\-a^{-1}&1\end{pmatrix}u(a)
= h(a)\begin{pmatrix}0&1\\-1&0\end{pmatrix}
\end{equation*}
and multiply on the right by the inverse of the same expression with
$a = 1$.

The matrix to the right of $h(a)$ in the preceding display conjugates
the upper unipotent subgroup to the lower one. Thus $\rho$ cannot be
trivial on the upper unipotent subgroup, for then it would be trivial
on both, hence on the whole group.

Write $\chi(x) = e^{\frac{2\pi ix}{n}}$. Since the upper unipotent
subgroup is abelian, the restriction of $\rho$ to this subgroup is a
sum of characters. By the preceding observation there is a nonzero
vector $v$ such that $\rho(u(x))v = \chi(sx)v$ for some $s \ne 0$ in
${\mathbb Z}_n$. For a unit $a$, apply $\rho(u(1))$ to
$\rho(h(a)^{-1})v$. Since $h(a)u(1)h(a)^{-1} = u(a^2)$, we get
$\chi(sa^2)\rho(h(a)^{-1})v$.

How many eigenvalues have we found? The order of $\chi(s)$ is
$r = \frac{n}{\gcd(s,n)} > 1$. Choose a prime $p \mid r$.
If $\chi(sa^2) = \chi(sb^2)$, then $r \mid a^2-b^2$, so
$a \equiv \pm b\bmod p$. Every nonzero residue modulo $p$ lifts
to a unit modulo $n$ by prescribing $1$ at all the other primes
dividing $n$ and using the Chinese remainder theorem. Lifting
$1,\ldots,\frac{p-1}{2}$ gives distinct eigenvalues, whence
$\dim\rho \ge \frac{p-1}{2} \ge \frac{\gamma(n)-1}{2}$.
\end{proof}

\subsection{Counting pairs with a unit corner}\label{sec:first-moment}

On restricting the sum in Cauchy--Schwarz to $\mathcal U$ we decrease
the denominator $\sum_T\nu(T)^2$ or leave it unchanged. How much
do we lose in the numerator? This amounts to counting the quadruples
in $A^4$ for which $ab+cd$ is a unit.

\begin{lemma}\label{lem:first-moment}
For every $t \in {\mathbb Z}_n^\times$ we have
$\sum_{\alpha,\beta \in {\mathbb Z}_n}\nu(t,\alpha,\beta) = |A|^2|D_t|$, and
consequently
\begin{equation*}
\sum_{T \in \mathcal U}\nu(T) = |A|^2\sum_{t \in {\mathbb Z}_n^\times}|D_t|.
\end{equation*}
Moreover
\begin{equation}\label{eq:nonunit}
\sum_{t \notin {\mathbb Z}_n^\times}|D_t| \le |A|^3n\sum_{p \mid n}\frac{1}{p},
\end{equation}
so that $\sum_{T \in \mathcal U}\nu(T) \ge \frac{1}{2}|A|^6$ whenever
\eqref{eq:unit-hyp} holds. For an odd prime power the same lower bound holds
for every nonempty $A$.
\end{lemma}

\begin{proof}
Each quadruple in $D_t$ leaves $S_{21}$ and $S'_{12}$ free
in $A$, giving the two identities. To prove \eqref{eq:nonunit},
fix $a,b,c$. For each prime $p\mid n$ at most $\frac{n}{p}$
choices of $d$ satisfy $d\equiv-abc^{-1}\bmod p$. By
\eqref{eq:unit-hyp} the union of these classes meets $A$ in
at most $\frac{|A|}{2}$ elements.

For $n=p^\ell$ choose $a,b,c,d$ independently and uniformly in
$A$. Represent $\xi=ab$ and $\eta=cd$ modulo $p$ by integers
between $-\frac{p-1}{2}$ and $\frac{p-1}{2}$. Neither is zero.
If their sum vanishes modulo $p$ it vanishes as an integer,
so their signs differ. Since $\Pr(\xi>0)=\Pr(\eta>0)=\kappa$,
say, independence gives
\begin{equation*}
\Pr(\xi+\eta = 0) \le 2\kappa(1-\kappa) \le \frac{1}{2},
\end{equation*}
and at least half of the ordered pairs of factors have a unit in the corner.
\end{proof}

\begin{proof}[Proof of Theorem \ref{thm:mixing}]
For $B=R(A)$ take $X=Y=\frac{1}{|B|}1_B$. Then
$(X*Y)(T)=\frac{\nu(T)}{|B|^2}$ and
$\|X-U\|_2^2=\frac{1}{|B|}-\frac{1}{N}$.
Squaring the convolution bound and multiplying by $|B|^4$ gives
\begin{equation*}
\sum_{T \in G}\left|\nu(T)-\frac{|B|^2}{N}\right|^2
\le \frac{N}{D(G)}\left(|B|-\frac{|B|^2}{N}\right)^2.
\end{equation*}
Add $\frac{|B|^4}{N}$ to both sides and use
$0\le 1-\frac{|B|}{N}\le 1$ to get
\begin{equation*}
\sum_{T \in G}\nu(T)^2 \le \frac{|B|^4}{N}+\frac{N|B|^2}{D(G)}.
\end{equation*}
Cauchy--Schwarz on the support of $\nu$ now shows that
\begin{equation}\label{eq:BNP}
|B\cdot B| \ge \frac{(\sum_T\nu(T))^2}{\sum_T\nu(T)^2}
\ge \frac{N}{1+\frac{N^2}{D(G)|B|^2}},
\end{equation}
and inserting the bound of Lemma \ref{lem:representation} proves
\eqref{eq:mixing-bound}.

We next sum over $\mathcal U$. Under either hypothesis
for \eqref{eq:local-main}, Lemma \ref{lem:first-moment} gives
$\sum_{T \in \mathcal U}\nu(T) \ge \frac{|B|^2}{2}$. Thus we lose at most a
factor of four in the numerator of the preceding estimate and the
denominator can only decrease. It follows that
\begin{equation}\label{eq:localized-mixing}
|(B\cdot B)\cap\mathcal U| \ge
\frac{N}{4\left(1+\frac{N^2}{D(G)|B|^2}\right)}
\ge \frac{1}{8}\min\left\{N,\frac{D(G)|A|^6}{N}\right\}.
\end{equation}
The first inequality in \eqref{eq:localized-mixing} and Lemma \ref{lem:representation} give
\eqref{eq:local-main}. Under \eqref{eq:mixing-hyp} we have
$D(G)|B|^2 \ge \frac{\gamma(n)-1}{2}|A|^6 \ge n^6$, since
$\gamma(n) \ge 3$. The inequality in \eqref{eq:SL-size} is strict,
so the quantity added to $1$ in the denominators in
\eqref{eq:BNP} and \eqref{eq:localized-mixing} is strictly less
than $1$. This gives both assertions.
\end{proof}

\begin{remark}[The fraction of pairs with a unit corner]\label{rem:even}
If $2 \mid n$, $ab+cd$ is even and we lose all the pairs. The
fixed-factor proof of Corollary \ref{cor:fourier-product} still
works for the whole group by Lemma \ref{lem:M}.

The factor $\frac{1}{2}$ for odd prime powers cannot be improved.
Take $n = 3^\ell$ and equally many elements of $A$ in each of the
classes $1,-1$ modulo $3$. Then $ab$ and $cd$ agree modulo $3$
exactly half the time, and it is precisely then that $ab+cd$ is a unit.

For $A = {\mathbb Z}_n^\times$, fix $a,b,c$. Of the $p-1$ choices
for $d$ modulo $p$ just one is excluded. Thus by the Chinese
remainder theorem the fraction of pairs we keep is
\begin{equation*}
\prod_{p \mid n}\left(1-\frac{1}{p-1}\right),
\end{equation*}
and the calculation works whenever $A$ is uniformly distributed on
the units modulo $\prod_{p \mid n}p$. Can we assume uniformity
modulo each $p$ separately? Take $A = \{1,2,4,8\}$ modulo $15$.
We get each unit twice modulo $3$ and once modulo $5$. But $A$
is a group, so $\frac{ab}{cd}$ is uniform on $A$. Of $2,3,5,9$
only $2$ is a unit modulo $15$. Thus $1+\frac{ab}{cd}$, and hence
$ab+cd$, is a unit one fourth of the time. The formula gives $\frac{3}{8}$.
\end{remark}

\section{Fourier analysis over the ring}
\label{sec:fourier}

We shall use the character $\chi(x) = e^{\frac{2\pi ix}{n}}$ of the
additive group of ${\mathbb Z}_n$. Observe that $\chi(m) \ne 1$ for every
nonzero $m$, even when $m$ is a zero divisor. Given
$f:{\mathbb Z}_n^d \to {\mathbb C}$, let
\begin{equation*}
\widehat f(m) = n^{-\frac{d}{2}}\sum_{x \in {\mathbb Z}_n^d}f(x)\chi(-x\cdot m),
\end{equation*}
where $m \in {\mathbb Z}_n^d$ and $x\cdot m = x_1m_1+\dots+x_dm_d$. With this
normalization the Fourier transform preserves the $\ell^2$ norm, while the
transforms in \cite{CI,NV} carry an additional factor $n^{-\frac{d}{2}}$. For
a set $F$ we write $1_F$ for its indicator function, and later we shall often
use the same letter for a set and its indicator function.

\begin{lemma}\label{lem:basic}
Let $f,g:{\mathbb Z}_n^d \to {\mathbb C}$. Then
\begin{equation}\label{eq:orthogonality}
\sum_{x \in {\mathbb Z}_n^d}\chi(x\cdot m) =
\begin{cases}n^d&\text{if }m = 0,\\ 0&\text{if }m \ne 0,\end{cases}
\end{equation}
the function $f$ is recovered from its Fourier transform by
\begin{equation}\label{eq:inversion}
f(x) = n^{-\frac{d}{2}}\sum_{m \in {\mathbb Z}_n^d}\chi(x\cdot m)\widehat f(m),
\end{equation}
the Plancherel identity
\begin{equation}\label{eq:plancherel}
\sum_{m \in {\mathbb Z}_n^d}|\widehat f(m)|^2 = \sum_{x \in {\mathbb Z}_n^d}|f(x)|^2
\end{equation}
holds, and the convolution $(f*g)(x) = \sum_{y \in {\mathbb Z}_n^d}f(y)g(x-y)$
satisfies
\begin{equation}\label{eq:convolution}
\widehat{f*g} = n^{\frac{d}{2}}\widehat f\widehat g.
\end{equation}
\end{lemma}

\begin{proof}
If $m = 0$, the sum in \eqref{eq:orthogonality} is $n^d$. Otherwise,
choose $j$ such that $m_j \ne 0$. Translating $x$ by the $j$th coordinate
vector leaves the sum unchanged and multiplies it by $\chi(m_j) \ne 1$.
Thus the sum is zero.

Substituting the definition of $\widehat f$ on the right hand side of
\eqref{eq:inversion}, we see that the coefficient of $f(y)$ is
$n^{-d}\sum_m\chi((x-y)\cdot m)$. This is $1$ if $x = y$ and $0$ otherwise.
The same sum occurs as the coefficient of $f(x)\overline{f(y)}$ upon
expanding the left hand side of \eqref{eq:plancherel} and replacing
$m$ by $-m$. Finally, to obtain \eqref{eq:convolution} we set $z = x-y$
in the definition of $\widehat{f*g}$. The character factors as
$\chi(-y\cdot m)\chi(-z\cdot m)$, and each of the two sums contributes
a factor of $n^{\frac{d}{2}}$. One of these cancels the normalizing
factor in the definition of $\widehat{f*g}$.
\end{proof}

Suppose, for example, that we sum only over the even frequencies
modulo $2k$. The characters at $x$ and $x+k$ then agree. Thus
in the proof of \eqref{eq:plancherel} we pick up the terms with
$y = x+k$ as well as those with $y = x$. We need the following
version of \eqref{eq:orthogonality} for the subgroup of frequencies
that occurs when we multiply by a nonunit.

\begin{lemma}[Plancherel over a subgroup]\label{lem:subgroup}
Let $H$ be a subgroup of ${\mathbb Z}_n^d$ and let
$H^\perp = \{y \in {\mathbb Z}_n^d:y\cdot m = 0\text{ for all }m \in H\}$. Then for
every $y \in {\mathbb Z}_n^d$
\begin{equation*}
\sum_{m \in H}\chi(y\cdot m) = |H|1_{H^\perp}(y),
\end{equation*}
and consequently, for every $f:{\mathbb Z}_n^d \to {\mathbb C}$,
\begin{equation}\label{eq:subgroup-plancherel}
\sum_{m \in H}|\widehat f(m)|^2
= \frac{|H|}{n^d}\sum_{\substack{x,x' \in {\mathbb Z}_n^d\\ x-x' \in H^\perp}}
f(x)\overline{f(x')}.
\end{equation}
\end{lemma}

\begin{proof}
Denote the character sum by $S$. For each $m_0 \in H$ the change
of variables $m \mapsto m+m_0$ gives $S = \chi(y\cdot m_0)S$.
Thus $S \ne 0$ implies $y \in H^\perp$, in which case $S = |H|$.
To get \eqref{eq:subgroup-plancherel}, expand
\begin{equation*}
|\widehat f(m)|^2 = n^{-d}\sum_{x,x' \in {\mathbb Z}_n^d}f(x)\overline{f(x')}\chi(-(x-x')\cdot m),
\end{equation*}
and sum over $m \in H$. The inner sum is $|H|$ precisely when
$x-x' \in H^\perp$ and vanishes in all other cases.
\end{proof}

For $H = {\mathbb Z}_n^d$ only the pairs $x = x'$ contribute, giving
\eqref{eq:plancherel}. In our application the coordinates of $m$ run
over subgroups of the form $g{\mathbb Z}_n$ and the equality of the
corresponding coordinates of $x$ and $x'$ is replaced by a congruence
modulo $\frac{n}{g}$.

\begin{lemma}[Two facts about ${\mathbb Z}_n$]\label{lem:ring-facts}
For $u \in {\mathbb Z}_n$ write $g_u = \gcd(u,n)$, so that $g_0 = n$. The map
$x \mapsto ux$ on ${\mathbb Z}_n$ has image $g_u{\mathbb Z}_n$, a subgroup of
order $\frac{n}{g_u}$, and every element of the image has exactly $g_u$
preimages, which form a residue class modulo $\frac{n}{g_u}$. For each
divisor $g$ of $n$, every residue class modulo $\frac{n}{g}$ contains
exactly $g$ elements of ${\mathbb Z}_n$. Moreover
$(g{\mathbb Z}_n)^\perp = \frac{n}{g}{\mathbb Z}_n$ for $g \mid n$, and the subgroup
$H = g_1{\mathbb Z}_n \times \dots \times g_d{\mathbb Z}_n$ has
$|H| = \prod_i\frac{n}{g_i}$ and $H^\perp = \prod_i\frac{n}{g_i}{\mathbb Z}_n$.
Finally, if $u \ne 0$, then $g_u$ is a proper divisor of $n$, and therefore
$g_u \le \frac{n}{\gamma(n)}$.
\end{lemma}

\begin{proof}
Write $n = g_u q$ and $u = g_u v$. Since $\gcd(v,q) = 1$, we have
$ux = ux'$ modulo $n$ precisely when $x = x'$ modulo $q$.
In general, reduction modulo $\frac{n}{g}$ identifies the $g$
elements $x+j\frac{n}{g}$, $0 \le j < g$. In our case we get
$g_u$ preimages for each of $q$ values. As all the values are
multiples of $g_u$, the image is $g_u{\mathbb Z}_n$.

To annihilate $g{\mathbb Z}_n$ it suffices to annihilate $g$.
The condition is $gy = 0$ modulo $n$, or $\frac{n}{g} \mid y$. For a product
of subgroups we may test one coordinate at a time. Finally, if
$u \ne 0$, then $\frac{n}{g_u}$ has a prime divisor, which is at
least $\gamma(n)$.
\end{proof}

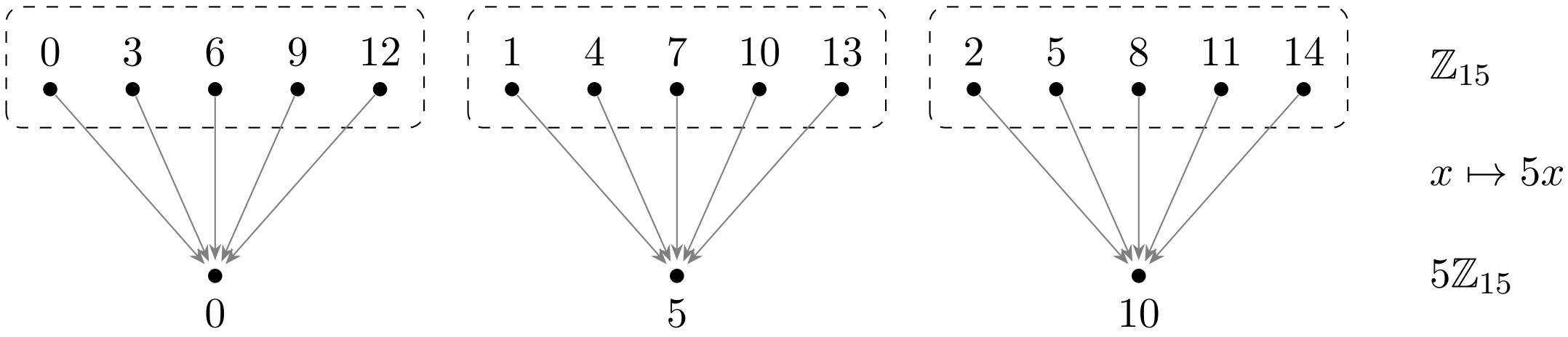
\begin{figure}[ht]
\centering
\begin{tikzpicture}[
  dot/.style={circle,fill,inner sep=1.3pt},
  arr/.style={-{Stealth[length=1.5mm]},gray,shorten >=2pt}]
\foreach \g/\target in {0/0,1/5,2/10} {
  \draw[rounded corners,dashed] ({4.2*\g-0.4},1.35) rectangle ({4.2*\g+3.4},2.45);
  \node[dot,label={[font=\small]below:$\target$}] (b\g) at ({4.2*\g+1.5},0) {};
  \foreach \k in {0,...,4} {
    \pgfmathtruncatemacro{\elt}{\g+3*\k}
    \node[dot,label={[font=\small]above:$\elt$}] (a\g\k) at ({4.2*\g+0.75*\k},1.7) {};
    \draw[arr] (a\g\k) -- (b\g);
  }
}
\node[anchor=west,font=\small] at (12.4,1.9) {${\mathbb Z}_{15}$};
\node[anchor=west,font=\small] at (12.4,0.95) {$x \mapsto 5x$};
\node[anchor=west,font=\small] at (12.4,0) {$5{\mathbb Z}_{15}$};
\end{tikzpicture}
\caption{Multiplication by $5$ on ${\mathbb Z}_{15}$. Each of $0$, $5$ and $10$
has five preimages, and they form a single residue class modulo $3$. In the
sum over $\alpha$ in Proposition \ref{prop:Sigma}, the map
$\alpha \mapsto -\alpha u$ repeats each element of its image $\gcd(u,n)$ times
in the same way.}
\label{fig:fibers}
\end{figure}

For example, in Figure \ref{fig:fibers}, $5x = 5x'$ modulo $15$ if and
only if $x = x'$ modulo $3$. As $u$ runs over the nonzero elements of
${\mathbb Z}_n$, $g_u$ runs over the $\tau(n)-1$ proper divisors of $n$.
In the decomposition used by Nguyen and Vinh \cite{NV}, we write a
nonzero frequency $s$ as $n_\beta\bar s$, where $n_\beta = \gcd(s,n)$
and $\bar s$ is a unit modulo $n'_\beta = \frac{n}{n_\beta}$.
Each coordinate modulo $n'_\beta$ has $n_\beta$ lifts, giving
$n_\beta^d$ lifts in $d$ dimensions. Since $s \ne 0$ we have
$n'_\beta > 1$, whence $n'_\beta \ge \gamma(n)$.

For $n = p^\ell$ there are $(\ell+1)^2-1$ terms in \eqref{eq:M}.
Nevertheless, for odd $p$, three of them already give at least
half of $M(n)$. They correspond to $g,h \in \{n,\frac{n}{p}\}$
with $(g,h) \ne (n,n)$.

\begin{lemma}\label{lem:M}
For every $n \ge 2$,
\begin{equation*}
3n\sum_{p \mid n}\frac{1}{p} \le M(n) \le \tau(n)^2\frac{n}{\gamma(n)}.
\end{equation*}
If $n = p^\ell$ with $p \ge 3$ prime, then $M(n) \le \frac{6n}{p}$, and $M(p) = 3$
for every prime $p$.
\end{lemma}

\begin{proof}
In \eqref{eq:M} replace each divisor by its complementary divisor.
Since $\frac{\min(g,h)}{n}$ is the reciprocal of the larger of
$k = \frac{n}{g}$ and $l = \frac{n}{h}$, we obtain
\begin{equation*}
M(n) = n\sum_{\substack{k \mid n,l \mid n\\ (k,l) \ne (1,1)}}\frac{1}{\max(k,l)}.
\end{equation*}
For each prime divisor $p$ of $n$, $\max(k,l) = p$ for the pairs $(1,p),(p,1)$ and $(p,p)$. These terms alone give the lower
bound. For the upper bound observe that $\max(k,l) \ge \gamma(n)$
for all $\tau(n)^2-1$ pairs in the sum.

For $n = p^\ell$ let us count the occurrences of $p^i$ in the original
sum. Of the $(\ell-i+1)^2$ pairs of divisors both divisible by $p^i$,
exactly $(\ell-i)^2$ have both entries divisible by $p^{i+1}$. The
difference is $2(\ell-i)+1$. Omitting the pair $(p^\ell,p^\ell)$ and
putting $j = \ell-1-i$ we obtain
\begin{equation*}
M(p^\ell) = \sum_{i = 0}^{\ell-1}(2(\ell-i)+1)p^i
= p^{\ell-1}\sum_{j = 0}^{\ell-1}(2j+3)p^{-j}
\le p^{\ell-1}\sum_{j = 0}^{\infty}(2j+3)p^{-j}
= p^{\ell-1}\frac{3p^2-p}{(p-1)^2},
\end{equation*}
where we used $\sum_{j \ge 0}p^{-j} = \frac{p}{p-1}$ and
$\sum_{j \ge 0}jp^{-j} = \frac{p}{(p-1)^2}$. The last fraction is at most $6$
exactly when $(3p-2)(p-3) \ge 0$, which holds for every $p \ge 3$. When $\ell = 1$
the sum consists of the single term $3$, whatever the prime $p$.
\end{proof}

\begin{figure}[ht]
\centering
\begin{tikzpicture}[scale=0.95]
\foreach \i in {0,...,4} {
  \foreach \j in {\i,...,4} {
    \fill[gray!\i5] (\i-0.5,\j-0.5) rectangle (\i+0.5,\j+0.5);
    \fill[gray!\i5] (\j-0.5,\i-0.5) rectangle (\j+0.5,\i+0.5);
    \node[font=\small] at (\i,\j) {$p^{\i}$};
    \ifnum\j>\i \node[font=\small] at (\j,\i) {$p^{\i}$}; \fi
  }
}
\draw[step=1,shift={(-0.5,-0.5)}] (0,0) grid (5,5);
\fill[white] (3.5,3.5) rectangle (4.5,4.5);
\draw (3.5,3.5) rectangle (4.5,4.5);
\draw[thick] (3.6,3.6) -- (4.4,4.4) (3.6,4.4) -- (4.4,3.6);
\foreach \a/\b in {0/0,0/4,4/0} {
  \draw[very thick] (\a-0.5,\b-0.5) rectangle (\a+0.5,\b+0.5);
}
\foreach \k in {0,...,4} {
  \node[font=\footnotesize] at (\k,-0.9) {$p^{\k}$};
  \node[font=\footnotesize] at (-0.95,\k) {$p^{\k}$};
}
\node[font=\small] at (2,-1.5) {$g$};
\node[font=\small] at (-1.6,2) {$h$};
\end{tikzpicture}
\caption{The weights $\min(g,h)$ in the definition \eqref{eq:M} of $M(n)$
for $n = p^4$. The crossed cell $(g,h) = (n,n)$ is excluded. The three cells
with heavy borders are the pairs $(1,1)$, $(1,n)$ and $(n,1)$, the only ones
present for a prime modulus, and each of them contributes $1$.}
\label{fig:divisor-grid}
\end{figure}
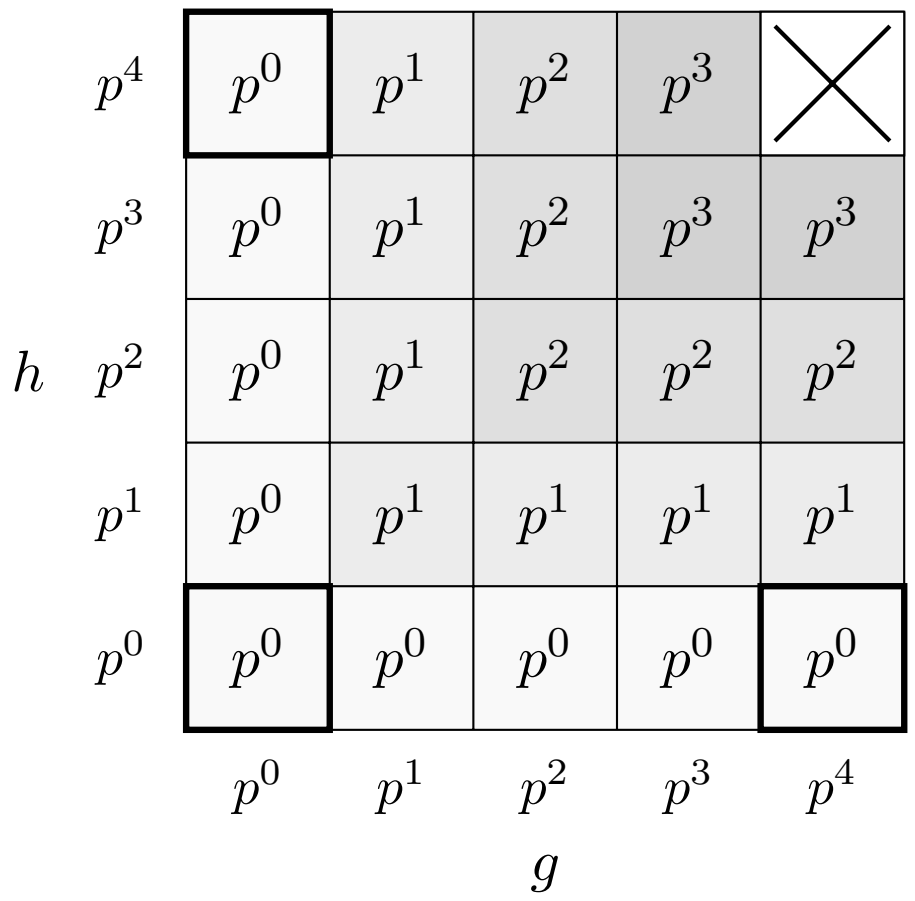

Figure \ref{fig:divisor-grid} shows the weights in this sum for $n = p^4$. The
three cells adjacent to the excluded corner have weight $p^3$ and the next
five have weight $p^2$, and they account for the two largest terms, $3p^3$
and $5p^2$, of the sum for $M(p^4)$.

\section{The three equations}\label{sec:equations}

We now count the number of ways of writing a given matrix $T$ as a
product $SS'$. Following \cite{CI}, we write
\begin{equation}\label{eq:SSprime}
S = \begin{pmatrix}a_{11}&a_{12}\\ a_{21}&a_{22}\end{pmatrix}
\text{ and }
S' = \begin{pmatrix}b_{11}&b_{21}\\ b_{12}&b_{22}\end{pmatrix},
\end{equation}
where $a_{11},a_{12},a_{21},b_{11},b_{12},b_{21} \in A$,
$a_{22} = a_{11}^{-1}(1+a_{12}a_{21})$ and
$b_{22} = b_{11}^{-1}(1+b_{12}b_{21})$. Observe that we have interchanged
the subscripts on $b_{12}$ and $b_{21}$. Thus the $(1,1)$ entry of $SS'$ is
$a_{11}b_{11}+a_{12}b_{12}$. Both $S$ and $S'$ run over the same set
$R(A)$ defined in \eqref{eq:RA}.

\subsection{Matrices with a unit in the corner}\label{sec:unit-corner}

Suppose that we know the first row and the first column of $T$.
Can we recover $T$? If $T_{11} = t$ is a unit, the answer is yes, since
$tT_{22} = 1+T_{12}T_{21}$. Writing $T_{12} = \alpha$ and $T_{21} = \beta$,
we have
\begin{equation*}
T(t,\alpha,\beta) = \begin{pmatrix}t&\alpha\\ \beta&t^{-1}(1+\alpha\beta)\end{pmatrix}.
\end{equation*}
Conversely, each choice of $t \in {\mathbb Z}_n^\times$ and
$\alpha,\beta \in {\mathbb Z}_n$ gives rise to a different element of
$\mathcal U$. It follows that $|\mathcal U| = \varphi(n)n^2$. Dividing by
the order of the group given in \eqref{eq:SL-size}, we get a factor of
$\frac{1-p^{-1}}{1-p^{-2}} = \frac{p}{p+1}$ for each prime divisor $p$
of $n$. Thus
\begin{equation}\label{eq:U-size}
|\mathcal U| = \prod_{p \mid n}\frac{p}{p+1}|\mathrm{SL}_2({\mathbb Z}_n)|.
\end{equation}
In particular, if $n$ has at most $k$ distinct prime divisors, the
proportion in question is at least $(\frac{3}{4})^k$, since $n$ is odd.
In general it is at least $\frac{\varphi(n)}{n} \gg \frac{1}{\log\log n}$.

One might try to deal with the remaining matrices by putting a different
entry in the upper-left corner. The difficulty is that all four entries
may be nonunits. For example, the matrix
\begin{equation*}
\begin{pmatrix}3&5\\10&12\end{pmatrix} \in \mathrm{SL}_2({\mathbb Z}_{15})
\end{equation*}
has determinant $36-50 \equiv 1\bmod15$, and each of its entries is divisible
by $3$ or by $5$.

\begin{lemma}\label{lem:three-eq}
Let $t \in {\mathbb Z}_n^\times$ and $\alpha,\beta \in {\mathbb Z}_n$, and let $S$
and $S'$ be as in \eqref{eq:SSprime}. Then $SS' = T(t,\alpha,\beta)$ if and
only if
\begin{equation}\label{eq:three}
\begin{gathered}
a_{11}b_{11}+a_{12}b_{12} = t,\\
b_{21}t+a_{12} = \alpha b_{11},\\
a_{21}t+b_{12} = \beta a_{11}.
\end{gathered}
\end{equation}
Consequently $\nu(T(t,\alpha,\beta))$ is the number of solutions
$(a_{11},a_{12},a_{21},b_{11},b_{12},b_{21}) \in A^6$ of the system
\eqref{eq:three}.
\end{lemma}

\begin{proof}
Multiplying out, we find $(SS')_{11} = a_{11}b_{11}+a_{12}b_{12}$,
$(SS')_{12} = a_{11}b_{21}+a_{12}b_{22}$ and
$(SS')_{21} = a_{21}b_{11}+a_{22}b_{12}$. Since
$b_{11}b_{22} = 1+b_{12}b_{21}$,
\begin{equation*}
b_{11}(SS')_{12} = a_{11}b_{11}b_{21}+a_{12}(1+b_{12}b_{21})
= b_{21}(a_{11}b_{11}+a_{12}b_{12})+a_{12} = b_{21}(SS')_{11}+a_{12},
\end{equation*}
and in the same way the relation $a_{11}a_{22} = 1+a_{12}a_{21}$ leads to
\begin{equation*}
a_{11}(SS')_{21} = a_{21}(SS')_{11}+b_{12}.
\end{equation*}
Now suppose that $(SS')_{11} = t$. The two identities above say precisely
that the last two equations in \eqref{eq:three} are equivalent to
$b_{11}((SS')_{12}-\alpha) = a_{11}((SS')_{21}-\beta) = 0$. We may cancel
$b_{11}$ and $a_{11}$ since both belong to $A$. This gives the desired
first row and first column. Since $t$ is a unit, the determinant
determines the remaining entry.
\end{proof}

\begin{figure}[ht]
\centering
\begin{tikzpicture}[font=\small,
  mat/.style={matrix of math nodes,left delimiter=(,right delimiter=),
    column sep=2mm,row sep=2mm,
    nodes={minimum width=9mm,minimum height=6mm,inner sep=1pt}},
  arr/.style={-{Stealth[length=2mm]},thick}]
\matrix (S) at (0,0) [mat] {
|[fill=gray!25]| a_{11} & |[fill=gray!25]| a_{12}\\
|[draw,dashed]| a_{21} & a_{22}\\};
\node at (1.65,0) {$\cdot$};
\matrix (Sp) at (3.3,0) [mat] {
|[fill=gray!25]| b_{11} & |[draw,dashed]| b_{21}\\
|[fill=gray!25]| b_{12} & b_{22}\\};
\node at (4.95,0) {$ = $};
\matrix (T) at (6.6,0) [mat] {
t & \alpha\\
\beta & \ast\\};
\draw[arr] (T-1-2.north) to[bend right=35]
  node[above,font=\footnotesize]{determines $b_{21}$} (Sp-1-2.north);
\draw[arr] (T-2-1.south) to[bend left=22]
  node[below,font=\footnotesize]{determines $a_{21}$} (S-2-1.south);
\end{tikzpicture}
\caption{The factors $S$ and $S'$ of \eqref{eq:SSprime} and their product
$T(t,\alpha,\beta)$, whose entry marked $\ast$ is $t^{-1}(1+\alpha\beta)$.
The shaded entries form a quadruple in $D_t$ and produce the upper-left
entry $t$. By the last two equations in \eqref{eq:three}, the entry $\alpha$
of the product then determines $b_{21}$ and the entry $\beta$ determines
$a_{21}$, so $\nu(t,\alpha,\beta)$ counts the quadruples in $D_t$ for which
both boxed entries lie in $A$.}
\label{fig:entries}
\end{figure}
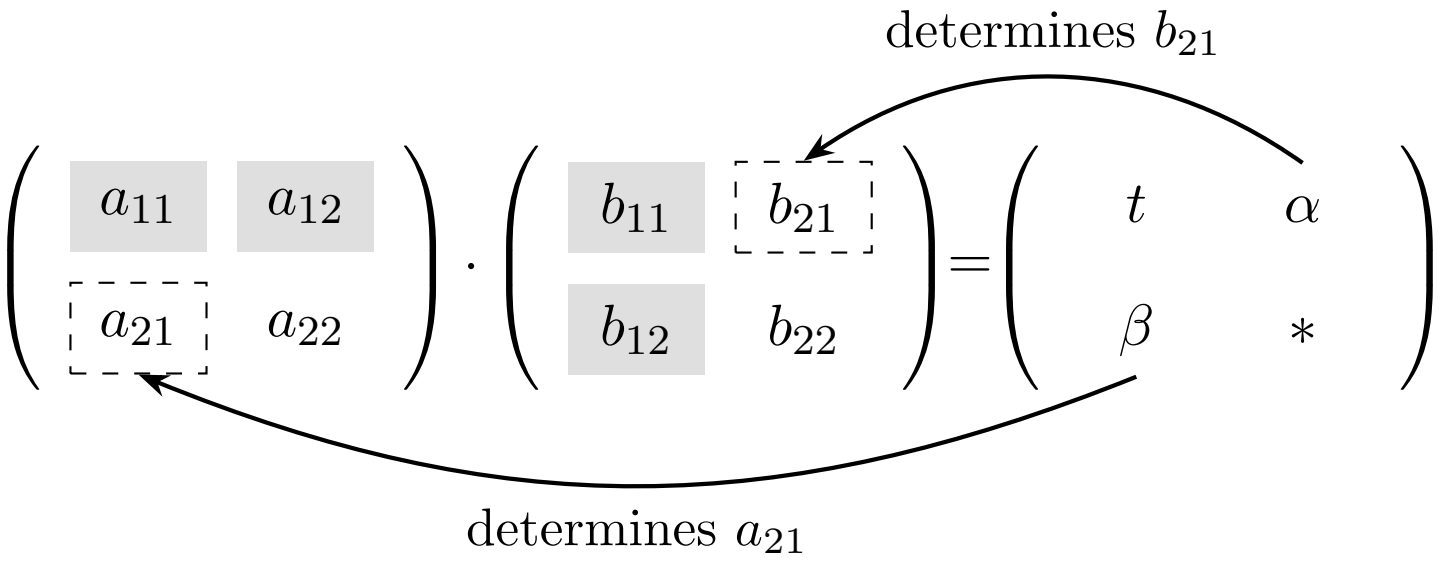

Let us now reverse the point of view. Fix $t,\alpha,\beta$ as above
and choose $a_{11},b_{11},a_{12},b_{12}$ satisfying the first equation
in \eqref{eq:three}. There is just one possibility for the two entries
of $S$ and $S'$ which are still at our disposal, namely
\begin{equation*}
b_{21} = t^{-1}(\alpha b_{11}-a_{12})\text{ and }a_{21} = t^{-1}(\beta a_{11}-b_{12}),
\end{equation*}
and we have a representation of $T(t,\alpha,\beta)$ if and only if
both entries belong to $A$. See Figure \ref{fig:entries}.

\subsection{The Fourier expansion}

Let $E = A \times A \subset {\mathbb Z}_n^2$. In the notation of
\eqref{eq:SSprime}, the solution set $D_t$ is
\begin{equation*}
D_t = \{(a_{11},b_{11},a_{12},b_{12}) \in A^4:a_{11}b_{11}+a_{12}b_{12} = t\}
\subset {\mathbb Z}_n^4.
\end{equation*}
Each quadruple in $A^4$ belongs to exactly one $D_t$, so
\begin{equation}\label{eq:Dt-sum}
\sum_{t \in {\mathbb Z}_n}|D_t| = |A|^4.
\end{equation}
Moreover, $|D_t|$ is the number of pairs $(x,y) \in E \times E$ with
$x\cdot y = t$, where $x = (a_{11},a_{12})$ and $y = (b_{11},b_{12})$, so $|D_t|$
is the incidence function $\mu(t)$ of \cite{NV} for the Cartesian product
$E = A \times A$ in dimension two.

\begin{lemma}[Fourier expansion of $\nu$]\label{lem:fourier-nu}
For $t \in {\mathbb Z}_n^\times$ and $\alpha,\beta \in {\mathbb Z}_n$,
\begin{equation}\label{eq:nu-expansion}
\nu(t,\alpha,\beta) = n\sum_{u,v \in {\mathbb Z}_n}
\widehat{D_t}(-\beta v,-\alpha u,u,v)\widehat E(tv,tu).
\end{equation}
\end{lemma}

\begin{proof}
Let $x = (a_{11},b_{11},a_{12},b_{12})$. We have already taken care of
the first equation by restricting $x$ to $D_t$. For the other two we
use \eqref{eq:orthogonality} with $d = 1$, summing in $u$ for the
equation involving $b_{21}$ and in $v$ for the one involving $a_{21}$.
It follows from \eqref{eq:three} and Lemma \ref{lem:three-eq} that
\begin{equation*}
\begin{aligned}
\nu(t,\alpha,\beta) = \frac{1}{n^2}\sum_{u,v \in {\mathbb Z}_n}
\sum_{x \in {\mathbb Z}_n^4}\sum_{(a_{21},b_{21}) \in {\mathbb Z}_n^2}
&D_t(x)E(a_{21},b_{21})\\
&\times \chi(u(b_{21}t+a_{12}-\alpha b_{11}))
\chi(v(a_{21}t+b_{12}-\beta a_{11})).
\end{aligned}
\end{equation*}
To see which Fourier coefficients occur, collect the terms involving
$x$. Their sum in the argument of the character is $x\cdot m$, where
$m = (-\beta v,-\alpha u,u,v)$. Indeed,
\begin{equation*}
x\cdot m = -\beta va_{11}-\alpha ub_{11}+ua_{12}+vb_{12}.
\end{equation*}
The remaining terms give $tva_{21}+tub_{21}$. Replacing $(u,v)$ by
$(-u,-v)$, we see that the sum in $x$ is $n^2\widehat{D_t}(m)$ and
the sum in $(a_{21},b_{21})$ is $n\widehat E(tv,tu)$. The factor
$n^2$ cancels the denominator, giving \eqref{eq:nu-expansion}.
\end{proof}

The term $(u,v) = (0,0)$ in \eqref{eq:nu-expansion} is
\begin{equation*}
\nu_0(t) = n\widehat{D_t}(0)\widehat E(0)
= n\cdot\frac{|D_t|}{n^2}\cdot\frac{|A|^2}{n} = \frac{|A|^2|D_t|}{n^2},
\end{equation*}
which does not depend on $\alpha$ and $\beta$, and we write
\begin{equation}\label{eq:split}
\nu(t,\alpha,\beta) = \nu_0(t)+\nu_{\mathrm{err}}(t,\alpha,\beta),
\end{equation}
where
\begin{equation}\label{eq:nu-err}
\nu_{\mathrm{err}}(t,\alpha,\beta) = n\sum_{(u,v) \ne (0,0)}
\widehat{D_t}(-\beta v,-\alpha u,u,v)\widehat E(tv,tu).
\end{equation}
By Lemma \ref{lem:first-moment}, $\nu_0(t)$ is the average of
$\nu(t,\alpha,\beta)$ over the $n^2$ pairs $(\alpha,\beta)$, so
$\nu_{\mathrm{err}}$ measures the deviation from this average at a given
pair. For $T = T(t,\alpha,\beta)$ we also write $\nu_0(T) = \nu_0(t)$ and
$\nu_{\mathrm{err}}(T) = \nu_{\mathrm{err}}(t,\alpha,\beta)$.

\subsection{The second moment method}

Whenever at least one product lies in $\mathcal U$, the Cauchy--Schwarz
inequality shows that
\begin{equation}\label{eq:CS}
|(R(A)\cdot R(A))\cap\mathcal U| = \#\{T \in \mathcal U:\nu(T) > 0\} \ge
\frac{(\sum_{T \in \mathcal U}\nu(T))^2}{\sum_{T \in \mathcal U}\nu(T)^2}.
\end{equation}
Lemma \ref{lem:first-moment} gives us a lower bound for the numerator
under the hypotheses stated there. As for the denominator, the mixed
term in the square of \eqref{eq:split} sums to zero for each $t$,
since $\nu_0(t)$ is the average over $\alpha$ and $\beta$. Thus we
need two estimates, one for the averages and one for the deviations
from these averages.

\section{The diagonal term and dot-product energy}\label{sec:diagonal}

Recall that the dot-product energy
\begin{equation*}
\mathcal E = \sum_{t \in {\mathbb Z}_n}|D_t|^2
\end{equation*}
is the number of solutions of $ab+cd = a'b'+c'd'$ with all eight variables in
$A$. Since $\nu_0$ does not depend on $\alpha$ and $\beta$, its second moment
over $\mathcal U$ is
\begin{equation}\label{eq:nu0-second}
\sum_{T \in \mathcal U}\nu_0(T)^2
= \sum_{t \in {\mathbb Z}_n^\times}\sum_{\alpha,\beta \in {\mathbb Z}_n}\frac{|A|^4|D_t|^2}{n^4}
\le \frac{|A|^4}{n^2}\mathcal E.
\end{equation}
The mean of $|D_t|$ over $t \in {\mathbb Z}_n$ is $\frac{|A|^4}{n}$, so
Cauchy--Schwarz shows that $\mathcal E \ge \frac{|A|^8}{n}$. The upper bound
in Proposition \ref{prop:energy} matches this up to a constant factor when
$|A| \ge n\gamma(n)^{-\frac{1}{3}}$, and its error term is
$o(\frac{|A|^8}{n})$ when $\frac{|A|\gamma(n)^{\frac{1}{3}}}{n} \to \infty$.

\begin{proof}[Proof of Proposition \ref{prop:energy}]
Let $\lambda(x) = \#\{(a,b) \in A^2:ab = x\}$ for $x \in {\mathbb Z}_n$. Then
$|D_t| = (\lambda*\lambda)(t)$, so by \eqref{eq:plancherel} and
\eqref{eq:convolution} with $d = 1$,
\begin{equation}\label{eq:E-fourier}
\mathcal E = \sum_t|(\lambda*\lambda)(t)|^2 = \sum_m|\widehat{\lambda*\lambda}(m)|^2
= \sum_m|n^{\frac{1}{2}}\widehat\lambda(m)^2|^2
= n\sum_{m \in {\mathbb Z}_n}|\widehat\lambda(m)|^4.
\end{equation}
For an analogous calculation over a finite field see Iosevich and
Koh \cite{IK}. There the fourth moment of the extension operator
applied to the indicator function of a subset of the paraboloid
counts, up to normalization, the quadruples $x+y = z+w$ in that
subset. In \eqref{eq:E-fourier} we count solutions of the same
equation in ${\mathbb Z}_n$, giving $x$ the weight $\lambda(x)$
and similarly for $y,z$ and $w$.

The term $m = 0$ equals $n(n^{-\frac{1}{2}}|A|^2)^4 = \frac{|A|^8}{n}$, and to
handle the terms with $m \ne 0$ we need a pointwise bound for
$\widehat\lambda(m)$ together with a bound for $\sum_m|\widehat\lambda(m)|^2$.

For the pointwise bound we write
$n^{\frac{1}{2}}\widehat\lambda(m) = \sum_{a \in A}\sum_{b \in A}\chi(-abm)$,
apply Cauchy--Schwarz in $a$, and extend the sum over $a$ from $A$ to all of
${\mathbb Z}_n$, which leads to
\begin{equation*}
|n^{\frac{1}{2}}\widehat\lambda(m)|^2
\le |A|\sum_{a \in A}\left|\sum_{b \in A}\chi(-abm)\right|^2
\le |A|\sum_{a \in {\mathbb Z}_n}\left|\sum_{b \in A}\chi(-abm)\right|^2
= |A|\sum_{b,b' \in A}\sum_{a \in {\mathbb Z}_n}\chi(-am(b-b')).
\end{equation*}
Divide by $n$ and apply \eqref{eq:orthogonality}. We are left with
$|A|$ times the number of pairs in $A^2$ with $mb = mb'$. For each
$b$ the possible $b'$ lie in its residue class modulo $\frac{n}{g_m}$.
By Lemma \ref{lem:ring-facts} this gives at most $|A|g_m$ pairs. Thus
\begin{equation}\label{eq:P-pointwise}
|\widehat\lambda(m)|^2 \le |A|^2\gcd(m,n) \le \frac{n|A|^2}{\gamma(n)}
\end{equation}
for $m \ne 0$, where we used $g_m \le \frac{n}{\gamma(n)}$.
This is the one dimensional argument of \cite[Theorem 2.3]{NV}
applied at a single frequency.

We use this bound on only two of the four factors in
$|\widehat\lambda(m)|^4$. For the other two, Plancherel gives
\begin{equation*}
\sum_{m \in {\mathbb Z}_n}|\widehat\lambda(m)|^2 = \sum_{x \in {\mathbb Z}_n}\lambda(x)^2
= \#\{(a,b,a',b') \in A^4:ab = a'b'\} \le |A|^3,
\end{equation*}
because $a'$ is a unit, so $b' = a'^{-1}ab$ is determined by $(a,b,a')$.
Combining this with \eqref{eq:P-pointwise}, we obtain
\begin{equation*}
\sum_{m \ne 0}|\widehat\lambda(m)|^4
\le \max_{m \ne 0}|\widehat\lambda(m)|^2\sum_{m \in {\mathbb Z}_n}|\widehat\lambda(m)|^2
\le \frac{n|A|^2}{\gamma(n)}\cdot|A|^3,
\end{equation*}
and multiplying by $n$ and adding the term $m = 0$ in \eqref{eq:E-fourier}
proves \eqref{eq:energy}.
\end{proof}

\begin{corollary}\label{cor:nu0}
We have
\begin{equation*}
\sum_{T \in \mathcal U}\nu_0(T)^2 \le \frac{|A|^{12}}{n^3}+\frac{|A|^9}{\gamma(n)}.
\end{equation*}
\end{corollary}

\begin{proof}
Insert \eqref{eq:energy} into \eqref{eq:nu0-second}.
\end{proof}

\begin{remark}[Pointwise estimates and energy]\label{rem:pointwise}
Chapman and Iosevich \cite{CI} use the pointwise estimate of \cite{HI} at
every $t \ne 0$. In the ring, the bound of \cite[Theorem 2.3]{NV}, which
covers all targets, requires $d > 2$ and says nothing in dimension two, while
for unit targets pointwise estimates are available in \cite{CIP,Vi} (see
also \cite[Theorems 2.1 and 2.2]{NV}).

The error term in \eqref{eq:energy} bounds
$\sum_t(|D_t|-\frac{|A|^4}{n})^2$. Over a finite field the same argument
shows that $\mathcal E \le \frac{|A|^8}{q}+q|A|^5$, so $|A| \gg q^{\frac{2}{3}}$
suffices for the energy to have order $\frac{|A|^8}{q}$, and the positive
proportion result of \cite{HI} for $A^2+A^2 = \{ab+cd:a,b,c,d \in A\}$ holds at
this same scale. For $t \ne 0$ the pointwise estimate of Hart and Iosevich
gives an asymptotic formula when $\frac{|A|}{q^{\frac{3}{4}}} \to \infty$. In the matrix count it is
the off-diagonal term that produces the exponent $\frac{5}{6}$.
\end{remark}

Why do we need the saving in \eqref{eq:energy}? Let us count the solutions of
$ab+cd = a'b'+c'd'$ in the most elementary way. Once we have chosen
$a,b,c,d,a',b',c'$, we know $d'$ since $c'$ is a unit. Using the
resulting estimate $\mathcal E \le |A|^7$ in place of \eqref{eq:energy}
gives the bound $\frac{|A|^{11}}{n^2}$ for
the contribution of $\nu_0$ to the second moment. Using
$\frac{1}{2}|A|^6$ as our lower bound for the first moment in
\eqref{eq:CS}, we could then get at most $\frac{n^2|A|}{4}$, even if
the contribution of $\nu_{\mathrm{err}}$ were zero. This is of order
$n^3$ only when $|A|$ is comparable to $n$.

Observe also that if we dropped $\gamma(n)$ from the denominator in
\eqref{eq:energy}, the error term alone would be $n^2|A|^5 \ge |A|^7$.
Thus any improvement on this elementary count in \eqref{eq:energy}
comes from the factor $\gamma(n)$. The example in Theorem
\ref{thm:sharp} illustrates the role of the smallest prime divisor of $n$.

\section{The off-diagonal term and sums over subgroups}
\label{sec:off-diagonal}

Fix $t \in {\mathbb Z}_n^\times$. Observe that in \eqref{eq:nu-err} the
factor $\widehat E(tv,tu)$ is independent of $\alpha$ and $\beta$.
We shall use Cauchy--Schwarz in $u,v$ and apply Plancherel to this
factor before summing in $\alpha$ and $\beta$. This leaves us with the sum
\begin{equation}\label{eq:Sigma-def}
\Sigma_t = \sum_{\alpha,\beta \in {\mathbb Z}_n}\sum_{(u,v) \ne (0,0)}
|\widehat{D_t}(-\beta v,-\alpha u,u,v)|^2.
\end{equation}

\begin{lemma}\label{lem:CS-main}
For $t \in {\mathbb Z}_n^\times$ and $\alpha,\beta \in {\mathbb Z}_n$,
\begin{equation*}
|\nu_{\mathrm{err}}(t,\alpha,\beta)|^2 \le n^2|A|^2\sum_{(u,v) \ne (0,0)}
|\widehat{D_t}(-\beta v,-\alpha u,u,v)|^2,
\end{equation*}
and hence
\begin{equation*}
\sum_{\alpha,\beta \in {\mathbb Z}_n}|\nu_{\mathrm{err}}(t,\alpha,\beta)|^2 \le n^2|A|^2\Sigma_t.
\end{equation*}
\end{lemma}

\begin{proof}
Applying Cauchy--Schwarz to \eqref{eq:nu-err}, we obtain
\begin{equation*}
|\nu_{\mathrm{err}}(t,\alpha,\beta)|^2 \le n^2\left(\sum_{(u,v) \ne (0,0)}
|\widehat{D_t}(-\beta v,-\alpha u,u,v)|^2\right)
\left(\sum_{(u,v) \in {\mathbb Z}_n^2}|\widehat E(tv,tu)|^2\right).
\end{equation*}
In the last factor we added the term at the origin. Changing
variables from $(u,v)$ to $(tv,tu)$ is permissible since $t$ is
a unit. Plancherel gives $|E| = |A|^2$ for this factor. The sum
of the first parenthesis in $\alpha,\beta$ is precisely $\Sigma_t$
by \eqref{eq:Sigma-def}, proving the second assertion.
\end{proof}

Consider the map $(\alpha,\beta,u,v) \mapsto (-\beta v,-\alpha u,u,v)$.
Over a field we can read off $u,v$ and then recover $\alpha,\beta$
provided $uv \ne 0$. Thus this part of $\Sigma_t$ is at most
$\sum_m|\widehat{D_t}(m)|^2 = |D_t|$, as in \cite{CI}. Over the
ring we can still read off $u,v$. The number of preimages may now
be large, but the image is correspondingly smaller. We use
Lemma \ref{lem:subgroup} to estimate the sum over this image.

\begin{proposition}\label{prop:Sigma}
For every $t \in {\mathbb Z}_n^\times$,
\begin{equation}\label{eq:Sigma-bound}
\Sigma_t \le M(n)|D_t|.
\end{equation}
\end{proposition}

\begin{proof}
Fix $(u,v) \ne (0,0)$ and let $g = g_u = \gcd(u,n)$ and $h = g_v = \gcd(v,n)$.
By Lemma \ref{lem:ring-facts}, the equation $-\beta v = m_1$ has $h$
solutions if $m_1 \in h{\mathbb Z}_n$ and none otherwise. Similarly,
$-\alpha u = m_2$ has $g$ solutions for $m_2 \in g{\mathbb Z}_n$ and none
otherwise. This includes, for example, $u = 0$, in which case $g = n$,
$m_2 = 0$ and $\alpha$ is arbitrary. See Figure \ref{fig:fibers}.
It follows that
\begin{equation*}
\sum_{\alpha,\beta \in {\mathbb Z}_n}|\widehat{D_t}(-\beta v,-\alpha u,u,v)|^2
= gh\sum_{m_1 \in h{\mathbb Z}_n}\sum_{m_2 \in g{\mathbb Z}_n}|\widehat{D_t}(m_1,m_2,u,v)|^2.
\end{equation*}
Sum first over all $u,v$ for which $g_u = g$, $g_v = h$. The last two
coordinates of the frequency are $u,v$ themselves. Thus we have
already accounted for all the repetitions in the factor $gh$. All the summands are
nonnegative, so we obtain an upper bound by summing over all multiples
$u$ of $g$ and $v$ of $h$. Since only
$(u,v) = (0,0)$ gives $(g,h) = (n,n)$, we obtain
\begin{equation}\label{eq:Sigma-grouped}
\Sigma_t \le \sum_{\substack{g \mid n,h \mid n\\(g,h) \ne (n,n)}}
gh\sum_{m \in H_{g,h}}|\widehat{D_t}(m)|^2,
\end{equation}
where $H_{g,h} = h{\mathbb Z}_n \times g{\mathbb Z}_n \times g{\mathbb Z}_n \times h{\mathbb Z}_n$
is a subgroup of ${\mathbb Z}_n^4$.

By Lemma \ref{lem:ring-facts}, $|H_{g,h}| = \frac{n^4}{g^2h^2}$ and
\begin{equation*}
H_{g,h}^\perp = \frac{n}{h}{\mathbb Z}_n \times \frac{n}{g}{\mathbb Z}_n
\times \frac{n}{g}{\mathbb Z}_n \times \frac{n}{h}{\mathbb Z}_n,
\end{equation*}
so Lemma \ref{lem:subgroup} yields
\begin{equation*}
\sum_{m \in H_{g,h}}|\widehat{D_t}(m)|^2
= \frac{1}{n^4}\cdot\frac{n^4}{g^2h^2}\cdot N_{g,h} = \frac{N_{g,h}}{g^2h^2},
\end{equation*}
where $N_{g,h}$ is the number of pairs $(x,x') \in D_t \times D_t$ with
$x-x' \in H_{g,h}^\perp$. Writing $x = (a_{11},b_{11},a_{12},b_{12})$ and
$x' = (a_{11}',b_{11}',a_{12}',b_{12}')$, the condition
$x-x' \in H_{g,h}^\perp$ says that $a_{11} \equiv a_{11}'$ and
$b_{12} \equiv b_{12}'$ modulo $\frac{n}{h}$, while $b_{11} \equiv b_{11}'$
and $a_{12} \equiv a_{12}'$ modulo $\frac{n}{g}$.

Fix $x \in D_t$. By Lemma \ref{lem:ring-facts} we have at most $h$
choices for $a_{11}'$ and at most $g$ for $b_{11}'$. How many ways
can we factor $t-a_{11}'b_{11}'$ as $a_{12}'b_{12}'$ subject to
the remaining congruences? In the list of factorizations neither
coordinate can occur twice since both factors are units. There are
at most $g$ possible first coordinates and at most $h$ possible second
coordinates. It follows that $N_{g,h} \le |D_t|gh\min(g,h)$.
Substituting in \eqref{eq:Sigma-grouped}, we get
\begin{equation*}
\Sigma_t \le \sum_{\substack{g \mid n,h \mid n\\(g,h) \ne (n,n)}}
gh\cdot\frac{|D_t|gh\min(g,h)}{g^2h^2}
= |D_t|\sum_{\substack{g \mid n,h \mid n\\(g,h) \ne (n,n)}}\min(g,h) = M(n)|D_t|.
\end{equation*}
\end{proof}

For a prime modulus $q$, the pairs $(1,1)$, $(1,q)$ and $(q,1)$
correspond, respectively, to $uv \ne 0$, $v = 0$ and $u = 0$, with
$(u,v) = (0,0)$ excluded. Each contributes at most $|D_t|$, giving
$\Sigma_t \le 3|D_t|$ by this application of the method of \cite{CI}.

To see the difference for composite $n$, let $p = \gamma(n)$ and take
$u = j\frac{n}{p}$ and $v = k\frac{n}{p}$, where $1 \le j,k \le p-1$.
Then $\chi(uz) = e^{\frac{2\pi ijz}{p}}$ and similarly for $\chi(vz)$.
Thus the last two equations in \eqref{eq:three} are being tested only
modulo $p$. We have $g = h = \frac{n}{p}$, so the contribution of all
these frequencies is bounded by $\frac{n}{p}|D_t|$. In the notation
of the proof of \cite[Theorem 2.3]{NV}, each of the two frequencies
corresponds to $n'_\beta = \gamma(n)$.

\begin{proof}[Proof of Theorem \ref{thm:fixed-corner}]
By \eqref{eq:split}, the quantity being squared in
\eqref{eq:fixed-variance} is $|\nu_{\mathrm{err}}(t,\alpha,\beta)|$. The
first assertion follows from Lemma \ref{lem:CS-main} and Proposition
\ref{prop:Sigma}. Indeed,
\begin{equation*}
\sum_{\alpha,\beta}|\nu_{\mathrm{err}}(t,\alpha,\beta)|^2
\le n^2|A|^2\Sigma_t \le M(n)n^2|A|^2|D_t|.
\end{equation*}
Suppose now that $s_t = |A|^2|D_t| > 0$. The sum of the multiplicities
is $s_t$. Thus on expanding the square in \eqref{eq:fixed-variance}
we get $\sum_{\alpha,\beta}\nu(t,\alpha,\beta)^2-\frac{s_t^2}{n^2}$
on the left, whence
\begin{equation*}
\sum_{\alpha,\beta}\nu(t,\alpha,\beta)^2
\le \frac{s_t^2}{n^2}+M(n)n^2s_t.
\end{equation*}
Exactly $H_t$ terms in this sum are nonzero. By Cauchy--Schwarz,
$s_t^2 \le H_t(\frac{s_t^2}{n^2}+M(n)n^2s_t)$, which gives
\eqref{eq:fixed-support}.
\end{proof}

\begin{corollary}\label{cor:main-second}
We have
\begin{equation*}
\sum_{T \in \mathcal U}\nu_{\mathrm{err}}(T)^2 \le M(n)n^2|A|^6.
\end{equation*}
\end{corollary}

\begin{proof}
We now sum over the units $t$. We may include the nonunits once we
have estimated $\Sigma_t$ by $M(n)|D_t|$, since $D_t$ is defined for
every $t$. By Lemma \ref{lem:CS-main}, \eqref{eq:Sigma-bound} and
\eqref{eq:Dt-sum}, we obtain
\begin{equation*}
\sum_{t \in {\mathbb Z}_n^\times}\sum_{\alpha,\beta \in {\mathbb Z}_n}|\nu_{\mathrm{err}}(t,\alpha,\beta)|^2
\le n^2|A|^2\sum_{t \in {\mathbb Z}_n^\times}\Sigma_t
\le n^2|A|^2M(n)\sum_{t \in {\mathbb Z}_n}|D_t| = M(n)n^2|A|^6.
\end{equation*}
\end{proof}

Observe that for a prescribed $t$ our bound depends on the number of
representations of $t$ as a dot product. In the last corollary all we
needed to know about these numbers was that $\sum_t|D_t| = |A|^4$.

\section{An elementary product bound}\label{sec:proofs}

\begin{figure}[ht]
\centering
\begin{tikzpicture}[
  box/.style={draw,rounded corners,align=center,inner sep=5pt,font=\small,text width=3.9cm},
  arr/.style={-{Stealth[length=2.2mm]},thick}]
\node[box] (nu) at (0,0) {count $\nu(T)$ for $T \in \mathcal U$\\
three equations \eqref{eq:three}};
\node[box] (first) at (-4.6,-2.4) {first moment\\
$\sum_{\mathcal U}\nu \ge \frac{1}{2}|A|^6$\\ Section \ref{sec:first-moment}};
\node[box] (nu0) at (0,-2.4) {main term $\nu_0$\\
dot-product energy $\mathcal E$\\ Section \ref{sec:diagonal}};
\node[box] (err) at (4.6,-2.4) {error $\nu_{\mathrm{err}}$\\
Plancherel over subgroups\\ Section \ref{sec:off-diagonal}};
\node[box] (cs) at (0,-4.9) {Cauchy--Schwarz \eqref{eq:CS}\\
Corollary \ref{cor:fourier-product}};
\draw[arr] (nu.west) -- (first.north);
\draw[arr] (nu) -- node[left,font=\footnotesize]{$(u,v) = (0,0)$} (nu0);
\draw[arr] (nu.east) -- node[above right,font=\footnotesize]{$(u,v) \ne (0,0)$} (err.north);
\draw[arr] (first) -- (cs);
\draw[arr] (nu0) -- (cs);
\draw[arr] (err) -- (cs);
\end{tikzpicture}
\caption{The count in $\mathcal U$ under \eqref{eq:unit-hyp}. The
expansion of $\nu$ in additive characters separates the frequency
$(u,v) = (0,0)$, which leads to the dot-product energy, from the remaining
frequencies, which are grouped according to their greatest common divisors
with $n$.}
\label{fig:roadmap}
\end{figure}
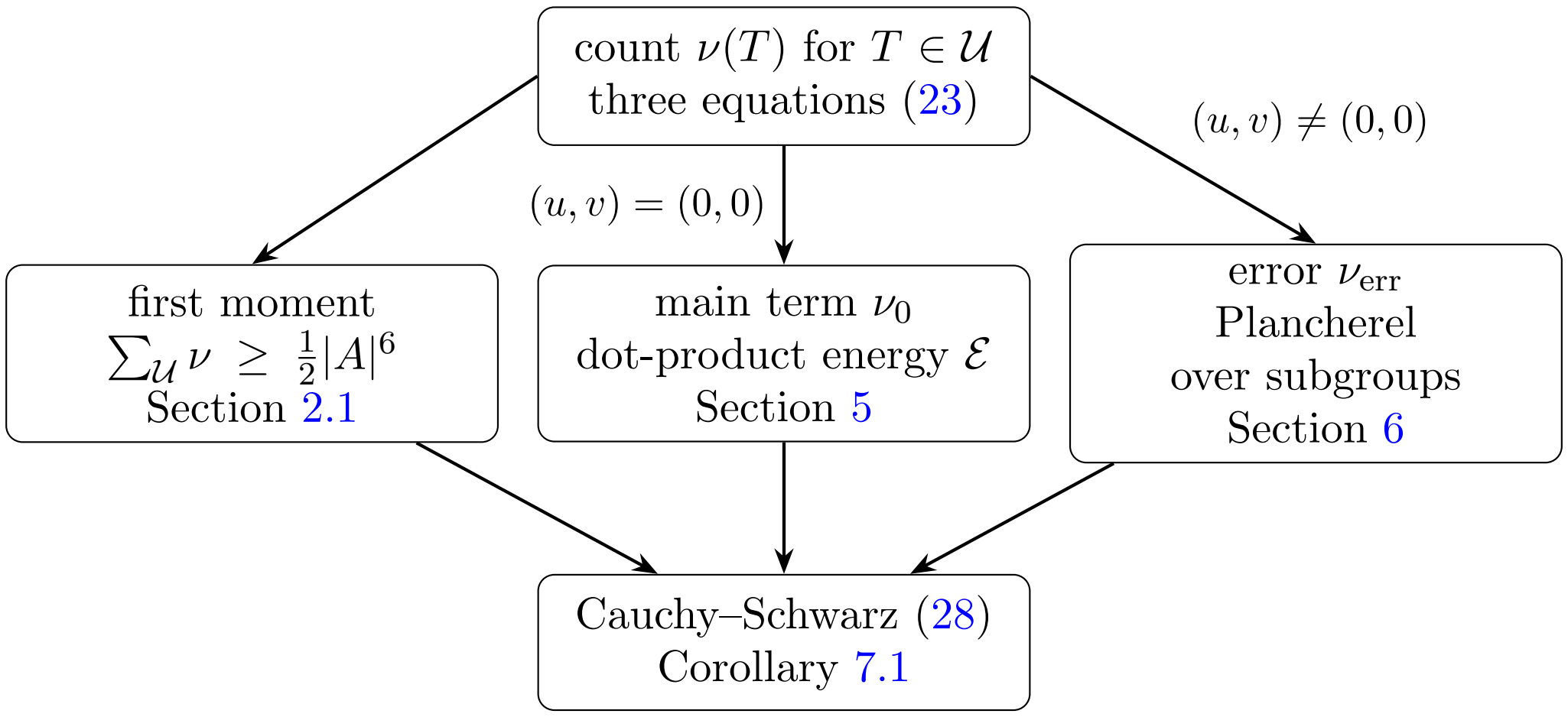

Let us see why it was convenient to keep $t$ fixed until now.
For a fixed $t$, the two terms in the decomposition of $\nu$ are
orthogonal as functions of $\alpha$ and $\beta$. We can therefore add
the estimates for their squares without losing a constant. The three
estimates we need are indicated in Figure \ref{fig:roadmap}.

\begin{corollary}\label{cor:fourier-product}
For every $A \subset {\mathbb Z}_n^\times$,
\begin{equation}\label{eq:main-bound}
|R(A)\cdot R(A)| \ge \frac{1}{12}
\min\left\{n^3,\gamma(n)|A|^3,\frac{|A|^6}{M(n)n^2}\right\}.
\end{equation}
Under \eqref{eq:unit-hyp}, the same lower bound holds for
$|(R(A)\cdot R(A))\cap\mathcal U|$.
\end{corollary}

\begin{proof}
We may suppose that $A$ is nonempty, since otherwise both sides of
\eqref{eq:main-bound} are zero. Suppose first that \eqref{eq:unit-hyp}
holds. By Lemma \ref{lem:first-moment} the sum of $\nu$ over $\mathcal U$
is at least $\frac{1}{2}|A|^6$. The same lemma tells us that for each
unit $t$,
\begin{equation*}
\sum_{\alpha,\beta \in {\mathbb Z}_n}\nu(t,\alpha,\beta)
= |A|^2|D_t| = n^2\nu_0(t).
\end{equation*}
Thus if we multiply \eqref{eq:split} by $\nu_0(t)$ and sum in $\alpha$
and $\beta$, the contribution of $\nu_{\mathrm{err}}$ is zero.
Squaring \eqref{eq:split} and applying Corollaries \ref{cor:nu0} and
\ref{cor:main-second}, we get
\begin{equation*}
\begin{aligned}
\sum_{T \in \mathcal U}\nu(T)^2
&= \sum_{T \in \mathcal U}\nu_0(T)^2+
  \sum_{T \in \mathcal U}|\nu_{\mathrm{err}}(T)|^2\\
&\le \frac{|A|^{12}}{n^3}+\frac{|A|^9}{\gamma(n)}+M(n)n^2|A|^6.
\end{aligned}
\end{equation*}
Dividing the numerator and denominator in \eqref{eq:CS} by $|A|^{12}$
we obtain
\begin{equation*}
|(R(A)\cdot R(A))\cap\mathcal U|
\ge \frac{1}{4}\cdot
\frac{1}{n^{-3}+\gamma(n)^{-1}|A|^{-3}+M(n)n^2|A|^{-6}},
\end{equation*}
which gives \eqref{eq:main-bound} in $\mathcal U$ upon replacing the
denominator by three times its largest summand.

What happens if $|A| < 2n\sum_{p \mid n}\frac{1}{p}$? In this case the
last term in the minimum is already smaller than $|R(A)|$. Indeed,
by Lemma \ref{lem:M}, $|A| < \frac{2}{3}M(n)$. Since $|A| \le n$,
\begin{equation*}
\frac{|A|^6}{M(n)n^2} \le \frac{|A|^4}{M(n)} < \frac{2}{3}|A|^3.
\end{equation*}
Fix $S \in R(A)$. The set $SR(A)$ has $|A|^3$ elements and is contained
in $R(A)\cdot R(A)$. This proves \eqref{eq:main-bound}.
\end{proof}

We have kept the term $\gamma(n)|A|^3$ in the minimum to indicate
just what the estimate for the dot products gives us. In fact,
$M(n) \ge \frac{3n}{\gamma(n)}$ and $|A| \le n$, so
$\frac{|A|^6}{M(n)n^2} \le \frac{1}{3}\gamma(n)|A|^3$.
Thus, once we know that \eqref{eq:unit-hyp} holds, it suffices to
ask how large $A$ must be in order that $|A|^6 \ge M(n)n^5$.

\begin{corollary}\label{cor:general}
Let $A \subset {\mathbb Z}_n^\times$ satisfy
\begin{equation}\label{eq:cor-hyp}
|A| \ge \tau(n)^{\frac{1}{3}}\gamma(n)^{-\frac{1}{6}}n.
\end{equation}
Then $|(R(A)\cdot R(A))\cap\mathcal U| \ge \frac{n^3}{12}
\ge \frac{|\mathrm{SL}_2({\mathbb Z}_n)|}{12}$.
\end{corollary}

\begin{corollary}\label{cor:prime-power}
Let $n = p^\ell$ with $p \ge 3$ prime and $\ell \ge 1$, and let
$A \subset {\mathbb Z}_{p^\ell}^\times$ satisfy
\begin{equation}\label{eq:pp-hyp}
|A| \ge 6^{\frac{1}{6}}p^{\ell-\frac{1}{6}}.
\end{equation}
Then $|(R(A)\cdot R(A))\cap\mathcal U| \ge \frac{p^{3\ell}}{12}$.
\end{corollary}

\begin{proof}[Proof of Corollaries \ref{cor:general} and \ref{cor:prime-power}]
Under \eqref{eq:cor-hyp}, the inequality $|A| \le n$ forces
$\tau(n)^2 \le \gamma(n)$. If $r$ is the number of distinct prime divisors of
$n$, then $2r \le 2^r \le \tau(n)$, and consequently
\begin{equation*}
2\sum_{p \mid n}\frac{1}{p} \le \frac{\tau(n)}{\gamma(n)}
\le \gamma(n)^{-\frac{1}{2}} \le \tau(n)^{\frac{1}{3}}\gamma(n)^{-\frac{1}{6}}
\le \frac{|A|}{n},
\end{equation*}
which verifies \eqref{eq:unit-hyp}. Lemma \ref{lem:M} shows that
$M(n) \le \frac{\tau(n)^2n}{\gamma(n)}$, so \eqref{eq:cor-hyp} implies
$|A|^6 \ge M(n)n^5$, and the last term in \eqref{eq:main-bound} is at least
$n^3$. The middle term is at least three times the last one, so the minimum
in \eqref{eq:main-bound} equals $n^3$, and Corollary \ref{cor:general}
follows.

For $n = p^\ell$ Lemma \ref{lem:M} shows that $M(n) \le \frac{6n}{p}$, so
\eqref{eq:pp-hyp} again implies $|A|^6 \ge M(n)n^5$. Since
$6^{\frac{1}{6}}p^{\frac{5}{6}} \ge 2$, it also implies $|A| \ge \frac{2n}{p}$,
which is \eqref{eq:unit-hyp} for a prime power, and Corollary
\ref{cor:fourier-product} proves Corollary \ref{cor:prime-power}.
\end{proof}

To compare these conclusions with mixing, observe that every prime divisor
of $n$ is at least $3$, so the product in \eqref{eq:SL-size} is at least the
telescoping product $\prod_{j = 3}^{\infty}(1-j^{-2}) = \frac{2}{3}$ and
$N \ge \frac{2}{3}n^3$. Lemmas \ref{lem:representation} and \ref{lem:M} then
show that
\begin{equation*}
\frac{D(G)|A|^6}{N} \ge \frac{\gamma(n)|A|^6}{3n^3}
\ge \frac{|A|^6}{M(n)n^2},
\end{equation*}
where we used $N \le n^3$. Substituting these estimates in
\eqref{eq:localized-mixing} gives at least the smaller of
$\frac{n^3}{12}$ and $\frac{|A|^6}{8M(n)n^2}$ under
\eqref{eq:unit-hyp}. This proves \eqref{eq:main-bound} in $\mathcal U$.
For $G$ use \eqref{eq:BNP} without any restriction on the nonempty
set $A$ of units. Since \eqref{eq:cor-hyp} and \eqref{eq:pp-hyp}
each imply \eqref{eq:mixing-hyp}, Theorem \ref{thm:mixing} gives
Corollaries \ref{cor:general} and \ref{cor:prime-power} as well.

The Fourier proof gives more information about the individual
$D_t$. Proposition \ref{prop:energy} bounds $\sum_t|D_t|^2$.
If we know a lower bound for $|D_t|$ at a single unit $t$,
Theorem \ref{thm:fixed-corner} tells us how many products we can
guarantee at that $t$.

\section{The obstruction from congruence subgroups}
\label{sec:sharp}

For a prime $p \mid n$ let
$\pi_p:\mathrm{SL}_2({\mathbb Z}_n) \to \mathrm{SL}_2({\mathbb Z}_p)$ be reduction
modulo $p$, and write $\Gamma(p) = \ker\pi_p$.

\begin{proof}[Proof of Theorem \ref{thm:sharp}]
Write $n = p^km$, $p \nmid m$. Which residues modulo $p^k$ reduce
to $1$ modulo $p$? They are $1+jp$, $0 \le j < p^{k-1}$, all units.
Pairing each with a unit modulo $m$ gives, by the Chinese remainder
theorem, every member of $A = \{a \in {\mathbb Z}_n^\times:a \equiv 1\bmod p\}$
exactly once. Thus $|A| = p^{k-1}\varphi(m) = \frac{\varphi(n)}{p-1}$.

Now reduce any $S \in R(A)$ modulo $p$. Three of its entries are $1$
and the determinant condition gives $a_{22} \equiv 2\bmod p$. Thus
$\pi_p(S) = S_0$ and $\pi_p(SS') = S_0^2$ for every $S,S' \in R(A)$, where
\begin{equation*}
S_0 = \begin{pmatrix}1&1\\1&2\end{pmatrix}
\text{ and }
S_0^2 = \begin{pmatrix}2&3\\3&5\end{pmatrix},
\end{equation*}
so that all the products belong to the same fiber. How large is this
fiber? By the proof of Lemma \ref{lem:representation} it suffices to lift
the upper and lower elementary matrices to see that $\pi_p$ is onto.
For these matrices we need only lift one entry. Each fiber is a coset
of $\Gamma(p)$ and consequently has cardinality
\begin{equation*}
\frac{|\mathrm{SL}_2({\mathbb Z}_n)|}{|\mathrm{SL}_2({\mathbb Z}_p)|}
= \frac{|\mathrm{SL}_2({\mathbb Z}_n)|}{p(p^2-1)}.
\end{equation*}
\end{proof}

\begin{figure}[ht]
\centering
\begin{tikzpicture}[arr/.style={-{Stealth[length=2.2mm]},thick}]
\fill[gray!35] (2,0) rectangle (3,2.4);
\fill[gray!15] (6,0) rectangle (7,2.4);
\draw (0,0) rectangle (9,2.4);
\foreach \x in {1,...,8} { \draw (\x,0) -- (\x,2.4); }
\node[font=\small] at (2.5,1.2) {$R(A)$};
\node[font=\small,align=center] at (6.5,1.2) {$R(A)$\\$\cdot$\\$R(A)$};
\node[font=\small,anchor=west] at (9.2,1.2) {$\mathrm{SL}_2({\mathbb Z}_n)$};
\draw (0,-1.6) -- (9,-1.6);
\foreach \x in {0,...,8} { \fill (\x+0.5,-1.6) circle (1.6pt); }
\node[font=\small,below] at (2.5,-1.65) {$S_0$};
\node[font=\small,below] at (6.5,-1.65) {$S_0^2$};
\node[font=\small,anchor=west] at (9.2,-1.6) {$\mathrm{SL}_2({\mathbb Z}_p)$};
\draw[arr] (4.5,-0.15) -- node[right,font=\small]{$\pi_p$} (4.5,-1.4);
\node[font=\footnotesize] at (4.5,2.75) {each column is a coset of $\Gamma(p)$};
\end{tikzpicture}
\caption{The congruence obstruction of Theorem \ref{thm:sharp}. The fibers
of the reduction map $\pi_p$ are the cosets of $\Gamma(p)$. When every
element of $A$ is congruent to $1$ modulo $p$, the set $R(A)$ lies in the
fiber over $S_0$ and $R(A)\cdot R(A)$ lies in the fiber over $S_0^2$, which
makes up a proportion $\frac{1}{p(p^2-1)}$ of the group. For $n = p^\ell$ both
columns are filled completely.}
\label{fig:congruence}
\end{figure}
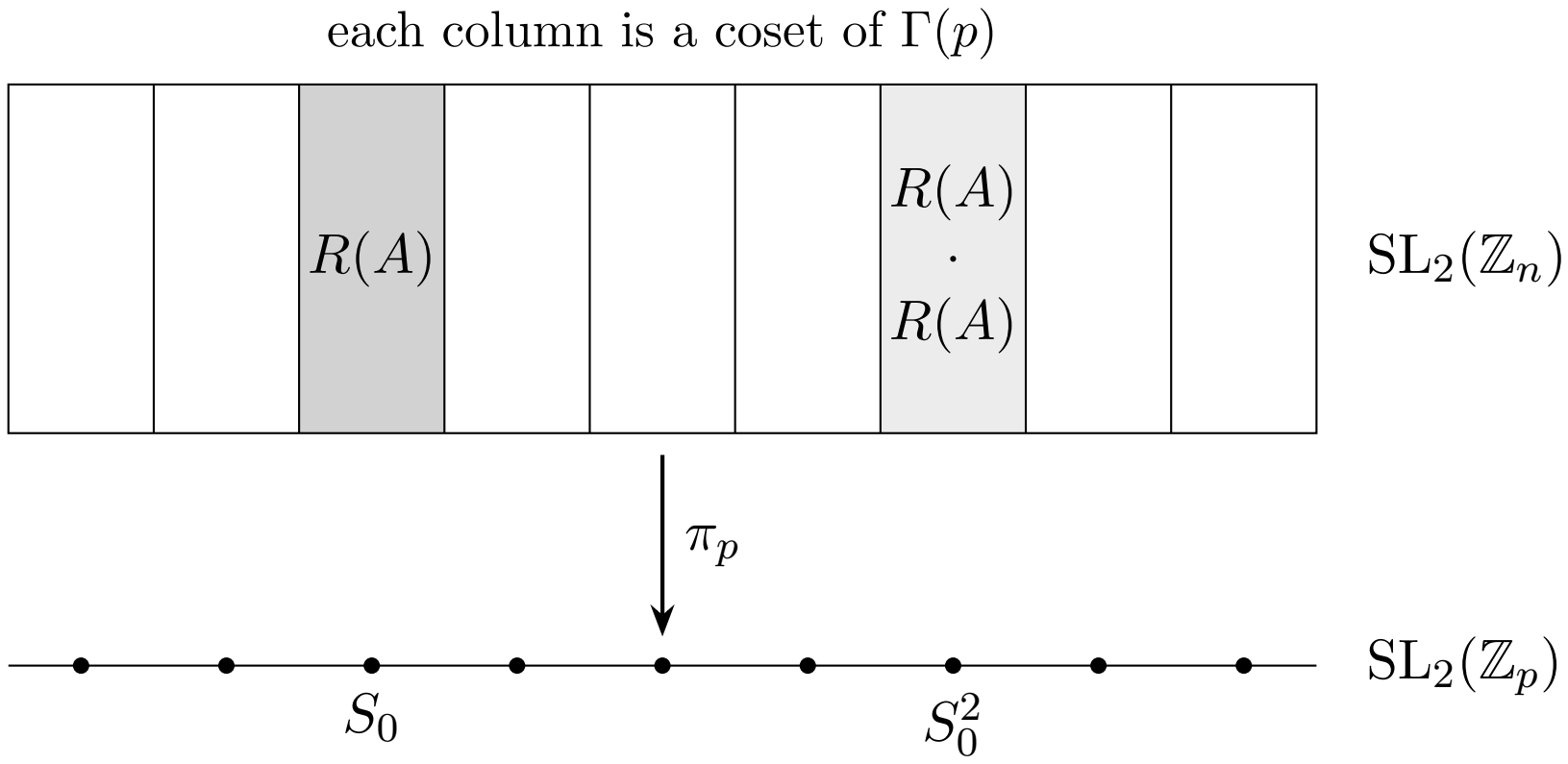

Suppose that $n = p^\ell$. In this case we can read off the reverse
inclusion in Figure \ref{fig:congruence}. Indeed, if $\pi_p(S) = S_0$,
then the three entries in question are $1$ modulo $p$ and are
automatically units modulo $p^\ell$. Thus $S \in R(A)$. It follows that
$R(A) = S_0\Gamma(p)$ and, by normality,
$R(A)\cdot R(A) = S_0^2\Gamma(p)$. Both sets have
$p^{3(\ell-1)}$ elements, in agreement with \eqref{eq:SL-size}.

For $\ell = 2$ compare this with \cite[Remark 4]{CI}. In both
cases the ambient ring has $q = p^2$ elements. In ${\mathbb F}_q$
take $A = {\mathbb F}_p^*$. Fixing one factor gives $(p-1)^3$
products and all the products lie in $\mathrm{SL}_2({\mathbb F}_p)$,
a group of order $p^3-p$. In ${\mathbb Z}_{p^2}$ we have exactly
$p^3$ products for $|A| = p$. Thus in either case a set of size
comparable to $q^{\frac{1}{2}}$ gives a proportion comparable to
$q^{-\frac{3}{2}}$. In the ring the proportion remains comparable
to $p^{-3}$ for every $\ell$, with $|A| = \frac{n}{p}$.

Let $B \subset {\mathbb F}_p^\times$ have $k$ elements and put
$A = \{a \in {\mathbb Z}_{p^\ell}:a\bmod p \in B\}$. Then
$|A| = k\frac{n}{p}$. In fact $R(A) = \pi_p^{-1}(R(B))$ since
membership is decided by three entries modulo $p$. The same
identity holds for the product sets. To see the reverse inclusion,
suppose $\pi_p(T) = UV$ with $U,V \in R(B)$. Lift the first row and
first column of $U$ to $A$ and use the determinant to complete the
matrix $S$. Then $\pi_p(S^{-1}T) = V$, so both $S$ and $S^{-1}T$
belong to $R(A)$. Consequently the number of products is exactly
$\frac{n^3}{p^3}|R(B)\cdot R(B)|$. Counting ordered pairs in
$R(B)^2$ gives
\begin{equation}\label{eq:lift-obstruction}
\frac{|R(A)\cdot R(A)|}{n^3} \le \frac{k^6}{p^3}.
\end{equation}
For $\ell = 1$ this simply counts the $k^6$ ordered pairs of
factors. For every $\ell$ the bound tends to zero if
$k = o(p^{\frac{1}{2}})$. Given $C > 0$ and $\theta > \frac{1}{2}$,
choose $k = \lceil Cp^{1-\theta}\rceil$. Then
$1 \le k \le Cp^{1-\theta}+1 = o(p^{\frac{1}{2}})$, so we may
choose such a $B$ for all sufficiently large $p$, while
$|A| = \frac{kn}{p} \ge Cnp^{-\theta}$.

One might ask whether we could simply require $|A| \ge n^{1-\theta}$
for some $\theta > 0$. Go back to the single residue class in Theorem
\ref{thm:sharp} and fix an integer $\ell > \frac{1}{\theta}$. Then
$|A| = p^{\ell-1} \ge p^{\ell(1-\theta)}$, whereas
$\frac{|R(A)\cdot R(A)|}{n^3} = p^{-3}$. Letting $p$ tend to infinity
shows why the saving in Corollary \ref{cor:prime-power} is expressed
in terms of $p$.

This example is the first of a family. For $1 \le j \le \ell$ the set
$A_j = 1+p^j{\mathbb Z}_{p^\ell}$ has $\frac{n}{p^j}$ elements, and every matrix
in $R(A_j)$ reduces modulo $p^j$ to $S_0$. By the argument used for
$\Gamma(p)$, each coset of the kernel $\Gamma(p^j)$ of reduction modulo $p^j$
has $\frac{n^3}{p^{3j}} = |R(A_j)|$ elements, so $R(A_j) = S_0\Gamma(p^j)$ and
$|R(A_j)\cdot R(A_j)| = \frac{n^3}{p^{3j}}$.

\section{Notes and questions}\label{sec:notes}

\subsection*{The source of the exponents}
The table compares the error terms in the elementary second moment bound over
a field and over the ring. For the diagonal term we have subtracted the main
term, which is $\frac{|A|^{12}}{q^3}$ over the field and
$\frac{|A|^{12}}{n^3}$ over the ring, and the last row records the resulting
sufficient size of $A$, up to an absolute constant.

\begin{center}
\begin{tabular}{@{}lll@{}}
\toprule
 & field ${\mathbb F}_q$ & ring ${\mathbb Z}_n$\\
\midrule
diagonal error term & $\frac{|A|^9}{q}$ & $\frac{|A|^9}{\gamma(n)}$\\
off-diagonal term & $3q^2|A|^6$ & $M(n)n^2|A|^6 \le \tau(n)^2\frac{n^3|A|^6}{\gamma(n)}$\\
Fourier threshold & $q^{\frac{5}{6}} = q\cdot q^{-\frac{1}{6}}$ & $\tau(n)^{\frac{1}{3}}n\gamma(n)^{-\frac{1}{6}}$\\
\bottomrule
\end{tabular}
\end{center}

\subsection*{Matrices that the product set can miss}
By \eqref{eq:U-size} a proportion $\prod_{p \mid n}\frac{p}{p+1}$ of
the matrices in our group belong to $\mathcal U$. Under either
\eqref{eq:cor-hyp} or \eqref{eq:pp-hyp} we obtain at least
$\frac{n^3}{12}$ of these matrices. Even if every product belongs to
$\mathcal U$, we may miss the identity.

\begin{proposition}\label{prop:squares}
Let $p \equiv 3\bmod4$ be prime, and let $A$ be the set of nonzero squares in
${\mathbb F}_p$. Then $R(A)\cdot R(A) \subset \mathcal U$ and
$I \notin R(A)\cdot R(A)$, and for all sufficiently large such primes $A$
satisfies the size hypothesis of Corollary \ref{cor:general}.
\end{proposition}

\begin{proof}
If $ab+cd = 0$, then $-1 = \frac{ab}{cd}$ is a square. If
$SS' = I$, then $S'_{12} = -S_{12}$, so again $-1$ is a square.
Both are impossible since $p \equiv 3\bmod 4$. Finally,
$\frac{|A|}{p^{\frac{5}{6}}} = \frac{1}{2}p^{\frac{1}{6}}(1-p^{-1})$
eventually exceeds $2^{\frac{1}{3}}$, as required by \eqref{eq:cor-hyp}.
\end{proof}

Write $\delta = T_{22}$. Instead of solving $t\delta-\alpha\beta = 1$
for $\delta$ we could solve for $\beta$ when $\alpha$ is a unit.
We would then count triples $(t,\alpha,\delta)$, with no restriction
on $t$, using a different system of equations. Since transposing
the factors and reversing their order interchanges $\alpha$ and
$\beta$ and preserves $t$, this would also treat a unit $\beta$.
The example modulo $15$ in Section \ref{sec:unit-corner} shows
that we may run out of units altogether.

\subsection*{The dependence on the smallest prime}
Put $p = \gamma(n)$. Why does the Fourier argument give the same
saving $p^{\frac{1}{6}}$ as Theorem \ref{thm:mixing}, even for
$n = p^\ell$? In Proposition \ref{prop:Sigma} keep only the pair
$g = h = \frac{n}{p}$. We bound its contribution to $\Sigma_t$ by
$\frac{n}{p}|D_t|$. Since $\sum_t|D_t| = |A|^4$, after multiplication
by $n^2|A|^2$ and summation over the units our bound is
$\frac{n^3}{p}|A|^6$. Dividing by $\frac{|A|^{12}}{n^3}$ gives
$\frac{1}{p}(\frac{n}{|A|})^6$. Already for this one pair we need
$|A| \ge np^{-\frac{1}{6}}$ to make the ratio at most one.

The terms in $\Sigma_t$ are squares. Thus we need a better estimate
within a divisor class or cancellation before Cauchy--Schwarz.
For $n = p^\ell$, $\ell \ge 2$, Theorem \ref{thm:CM} saves
$p^{\frac{1}{4}}$ at a cost of $\ell^{\frac{2}{3}}$. Even for
$\ell = 1$, \eqref{eq:lift-obstruction} rules out an exponent
greater than $\frac{1}{2}$.

\begin{question}
What is the largest $\theta$ for which there are constants $C,c > 0$ such that
\begin{equation*}
|A| \ge Cn\gamma(n)^{-\theta}
\Longrightarrow
|R(A)\cdot R(A)| \ge cn^3
\end{equation*}
for every odd $n$ and every $A \subset {\mathbb Z}_n^\times$? In particular, can
the saving $p^{-\frac{1}{4}}$ in Theorem \ref{thm:CM} be obtained with a
constant independent of $\ell$ and extended to arbitrary odd moduli?
\end{question}

\subsection*{The role of invertibility}
Suppose we let $a_{11},a_{12},a_{21}$ range over nonempty sets
$A,B,C$, respectively, where $A$ consists of units.
The formula
$a_{22} = a_{11}^{-1}(1+a_{12}a_{21})$ gives $|A||B||C|$ matrices
to which the group argument applies. Theorem \ref{thm:CM} of
Chapman and Marzullo allows nonunits in both off-diagonal
positions in $P(A)$.

Where would the Fourier proof change? In $ab+cd = t$ we have
$a,b \in A$, $c \in B$, $d \in C$. We can still solve $ab = a'b'$
for $b'$ as in Proposition \ref{prop:energy}. The analogous count
for $cd = c'd'$ can be quite different. For instance, if $0 \in C$
then $d = d' = 0$ alone gives $|B|^2$ solutions. We also divided
by $c$ modulo $p$ in \eqref{eq:nonunit} and by either $c$ or $d$
in Proposition \ref{prop:Sigma}. Thus we need both multiplicative
energy estimates and counts in residue classes for these sets.

\subsection*{Longer products}
By Proposition \ref{prop:squares} two factors need not suffice even
if $A$ consists of half the nonzero elements of the field. Four factors
suffice under \eqref{eq:mixing-hyp}. To see this, let
$W = R(A)\cdot R(A)$ and fix $T \in G$. By Theorem \ref{thm:mixing}
both $W$ and $TW^{-1}$ have more than half the elements of $G$.
Consequently $w = Tw'^{-1}$ for some $w,w' \in W$, giving $T = ww'$.
Since $\tau(n)^2 \ge 4$, \eqref{eq:cor-hyp} implies \eqref{eq:mixing-hyp}.

\begin{question}
Under the hypothesis of Corollary \ref{cor:general}, is
$R(A)\cdot R(A)\cdot R(A)$ all of $\mathrm{SL}_2({\mathbb Z}_n)$?
\end{question}

For fixed odd $p$, Dinai \cite{DiDiameter} proved a polylogarithmic diameter
bound for arbitrary generating sets of $\mathrm{SL}_2({\mathbb Z}/p^\ell{\mathbb Z})$,
and Bourgain and Gamburd \cite{BG} studied expansion and random walks over
prime power rings. A question suggested by the entry equations is which other
families of matrices admit a direct Fourier count of their products, over
fields or over rings.

\subsection{AI statement} ChatGPT was used for literature review, making diagrams, proofreading, and checking calculation. In several instances, ChatGPT spotted small errors in the calculations and explained how to correct them. The authors are responsible for all the results in the paper. 

\section*{Acknowledgements}  

The authors sincerely thank Professor Alex Iosevich for initiating this project and for the many helpful suggestions along the way.

\end{document}